%% file: main.tex
\documentclass[preprint,12pt]{elsarticle}
\usepackage[OT2,T1]{fontenc}
\usepackage[english]{babel}
\usepackage{lmodern}
\usepackage[left=2cm,right=2cm,top=2cm,bottom=2cm]{geometry}

\usepackage{amsmath, amssymb, amsthm}
\usepackage{dsfont}
\usepackage[all]{xy}
\usepackage{tikz-cd}
\usetikzlibrary{arrows.meta, positioning, calc}

\usepackage{xcolor, graphicx, subcaption, booktabs, float}
\usepackage[export]{adjustbox}
\usepackage{enumitem}
\usepackage{setspace}
\usepackage{fancyhdr}

\usepackage{hyperref} 
\hypersetup{
  pdftitle  = {The fundamental group of a complex bielliptic surface},
  pdfauthor = {Abhijit Manna, Tanya Kaushal Srivastava}
}

\DeclareSymbolFont{cyrletters}{OT2}{wncyr}{m}{n}
\DeclareMathSymbol{\Sha}{\mathalpha}{cyrletters}{"58}

\newtheorem{theorem}{Theorem}[section]
\newtheorem{proposition}[theorem]{Proposition}
\newtheorem{fact}[theorem]{Fact}
\newtheorem{lemma}[theorem]{Lemma}
\newtheorem{corollary}[theorem]{Corollary}
\newtheorem{definition}[theorem]{Definition}
\newtheorem{remark}[theorem]{Remark}

\newtheorem{maintheorem}{Theorem}

\begin{document}

\begin{frontmatter}
\title{The fundamental group of a complex bielliptic surface}

\author[iitgn]{Abhijit Manna\corref{cor1}}
\ead{mannaabhijit@iitgn.ac.in}

\author[iitgn]{Tanya Kaushal Srivastava}
\ead{ks.tanya@iitgn.ac.in}

\cortext[cor1]{Corresponding author.}

\affiliation[iitgn]{organization={Department of Mathematics, Indian Institute of Technology Gandhinagar},
            addressline={Palaj},
            city={Gandhinagar},
            postcode={382055},
            state={Gujarat},
            country={India}}

\begin{abstract}
In this article, we study the fundamental group of a complex bielliptic surface $S$ using its Albanese fibration $\pi:S\to C.$ We revisit the classical computation programme outlined by Friedman--Morgan, filling in the necessary details. This program gave a nice description for the fundamental group of Jacobian bielliptic but not non-Jacobian ones. Using generators adapted to the fibration $\pi$, we give an explicit representation of the fundamental group $\pi_1(S)$ in all seven types and write it as a semi-direct product $\mathbb{Z}^3 \rtimes \mathbb{Z}.$ This gives a uniform description. We compute the monodromy of $\pi$, and the analytic Tate--Shafarevich group of the associated basic elliptic surface in all seven Bagnera--de Franchis types. The Tate-Shafarevich class of $S$ has order $2$, $3$ and $2$ in types $(a2)$, $(b2)$ and $(c2)$, respectively, and it vanishes in the other four types. Finally, we show that each fundamental group is an orientable four-dimensional Bieberbach group with cyclic holonomy, and compute $H_1(S,\mathbb{Z}).$
\end{abstract}

\end{frontmatter}

\tableofcontents
\input{Introduction}
\input{Complex_bielliptic_surfaces}
\input{fundamental_group_exact_sequence_and_monodromy}
\input{Tate-Shafarevich_group}

\input{Euler_Class}

\input{fundamental_group_of_bielliptic_surfaces}

\end{document}

%% file: Introduction.tex
\section{Introduction}
Throughout by a \emph{surface}, we mean a smooth complex projective surface. Among the minimal algebraic surfaces of Kodaira dimension zero, the bielliptic surfaces (also known as hyperelliptic surfaces) are exactly those whose fundamental group is non-abelian \cite[Chapter~I, \S~2.2, p.31]{FM94}. In addition, they have a large fundamental group which is infinite. A bielliptic surface $S$ is a quotient $(E_1\times E_2)/G$ of a product of two elliptic curves by a finite subgroup $G\subset E_1$ acting freely on $E_1$ by translation and faithfully on $E_2$ with $E_2/G \cong \mathbb{P}^1.$ Every bielliptic surface admits two natural elliptic fibrations, one with base $\mathbb{P}^1$ and the other with base $E_1/G$, which is an elliptic curve. The latter fibration is the Albanese fibration of $S$.  These surfaces were classified by Bagnera and de~Franchis in \cite{BdF08} according to the isomorphism classes of the group $G.$ There are seven types, listed in Table~\ref{table:Bagnera-deFranchis_list} of Section~\ref{section:Bagnera--deFranchis_classification} (see also \cite[Chapter~VI]{Bea96} and \cite[Chapter~12]{Cil20}). Friedman and Morgan proved that two such surfaces are deformation equivalent if and only if their fundamental groups are isomorphic \cite[Chapter~I, Theorem~2.6, p.~31]{FM94}. They also proved that isomorphic fundamental groups force the surfaces to be diffeomorphic \cite[Chapter~II, Theorem~7.28, p.~215]{FM94}. Thus the fundamental group determines a bielliptic surface up to diffeomorphism.

The first presentation of $\pi_1(S)$ was given in 1975 by Umemura \cite{Ume75} using stable vector bundles over $S.$ Using Suwa's description \cite{Suw69} of a bielliptic surface as the quotient $A/\langle g_g\rangle$ of an abelian surface $A$ by a cyclic group of order $d(S)$, the order of the canonical divisor $K_S$, Umemura took as generators the four periods $g_1,g_2, g_3,g_4$ of $A$ together with a lift of $g_5.$ This gives the extension
$$\mathbf{0} \to \mathbb{Z}^4 \to \pi_1(S) \to \mathbb{Z}/{d(S)\mathbb{Z}} \to \mathbf{1}.$$
In Lemmas~2.1.5--2.1.11 of \cite{Ume75}, he listed the relations for each of the seven types (his types I\,i), I\,ii), \dots, IV are our $(a1)$, $(a2)$, \dots, $(d)$). With these presentations, Umemura classified the irreducible unitary representations of $\pi_1(S)$, and showed that their degrees divide $d(S)$ \cite[Theorem~2.11]{Ume75}. He then proved that every $H$-stable vector bundle with numerically trivial Chern classes on $S$ arises from such a representation \cite[Theorem~2.12]{Ume75}. His generators are adapted to the canonical cover $A\to S$, not to the Albanese fibration of $S.$

Friedman and Morgan studied $\pi_1(S)$ using elliptic fibrations. Let $\pi: S \to C=E_1/G$ be the Albanese fibration of $S.$ Then the base curve $C$ is an elliptic curve, and the fibration $\pi$ is a smooth proper morphism with each of its fibres isomorphic to the elliptic curve $E_2.$ Let $F$ be a general fibre of $\pi.$ Since $F$ is connected and $\pi_2(C)$ is trivial, the homotopy exact sequence of $\pi$ gives the short exact sequence 
\begin{equation} \label{intro_equation:first_equation}
    \mathbf{1} \rightarrow \pi_1(F) \xrightarrow{i_*} \pi_1(S) \xrightarrow{\pi_*} \pi_1(C) \rightarrow  \mathbf{1},
\end{equation}
where $i:F \hookrightarrow S$ is the inclusion of the fibre $F$ into the surface $S.$ Since $\pi_1(F)\cong\mathbb{Z}^2$ is abelian, the short exact sequence \eqref{intro_equation:first_equation} is a group extension. Conjugation by lifts of base loops gives the monodromy action $\rho$ of $\pi_1(C)$ on the fibre lattice $\pi_1(F)$, and \eqref{intro_equation:first_equation} determines and extension class $e(S,\pi) \in H^2(\pi_1(C), \pi_1(F))$ for this action.  Friedman and Morgan identify this class with the Euler class of $\pi$ \cite[Chapter~I, Lemma~5.26]{FM94}. They showed that the Euler class is the image of the class of $S$ in the analytic Tate--Shafarevich group of the basic elliptic surface associated to $\pi.$ Their proof of the diffeomorphism theorem, however, uses the other fibration $S\to E_2/G\cong\mathbb{P}^1$, whose fibre group is the centre of $\pi_1(S)$ \cite[Chapter~II, Lemma~7.27]{FM94}. They conclude with a remark that the seven families could also be studied through \eqref{intro_equation:first_equation}, since they are distinguished by the order of the image of $\rho$ and by the extension class \cite[p.~216]{FM94}. This wasn't carried out in \cite{FM94}; the class $e(S,\pi)$ was not computed, its order was not determined, and it was not related to the existence of sections of $\pi.$ In the first part of this article our goal is to carry out this programme. We compute the monodromy, the Tate--Shafarevich class and the extension class of the Albanese fibration for each of the seven types. We then give presentations of $\pi_1(S)$ in terms of generators adapted to the Albanese fibration.

Let $H\subseteq G$ be the subgroup acting on $E_2$ by translation only, and put $n=|G/H|.$ In Section~\ref{section:fundamental_group_exact_seqeunce_and_monodromy} we show that the monodromy $\rho$ factors through $G/H$, which is cyclic of order $n\in \{2,3,4,6\}$, and we compute the monodromy matrices $A_n$ explicitly for all seven types (Table~\ref{table:monodromy_matrices}). 

The existence of a section of $\pi$ is one of the basic geometric questions about the fibration. It is also related to the splitting of the extension \eqref{intro_equation:first_equation}, since a section of $\pi$ gives a splitting of the short exact sequence. Our first theorem shows that these two questions have the same answer.

\begin{maintheorem}\label{intro_theorem:first_theorem}
    Let $S$ be a complex bielliptic surface with its Albanese fibration $\pi:S\to C.$ Then the following are equivalent:
    \begin{itemize}[itemsep=0pt, parsep=0pt, topsep=3pt]
        \item[(i)] $\pi$ admits an algebraic section;
        \item[(ii)] $\pi$ admits a holomorphic section;
        \item[(iii)] $\pi$ admits a continuous section;
        \item[(iv)] the short exact sequence \eqref{intro_equation:first_equation} splits, i.e., $e(S,\pi)=0.$
    \end{itemize}
    These conditions hold exactly when $G$ is cyclic, i.e., when $S$ is of type $(a1)$, $(b1)$, $(c1)$ or $(d).$ 
\end{maintheorem}

As is standard in literature,  we refer to the types $(a1)$, $(b1)$, $(c1)$ and $(d)$ as \emph{Jacobian types}, and the remaining types $(a2)$, $(b2)$ and $(c2)$ as \emph{non-Jacobian types}. 

The proof of Theorem~\ref{intro_theorem:first_theorem} (Theorem~\ref{theorem:equivalence_of_algebraic_holomorphic_and_topological_sections} and Proposition~\ref{proposition:pi_admits_holomorphic_section_iff_S_is_Jacobian}) uses the analytic Tate--Shafarevich group $\Sha^{\text{an}}(B/C)$ of the basic elliptic surface $\pi_B:B\to C$ associated with the Albanese fibration $\pi.$ We construct $B$ explicitly as the quotient of $E_1\times E_2$ by the linear part of the action of $G$ (Proposition~\ref{proposition:basic_elliptic_surface_of_a_bielliptic_surface}), and we compute $\Sha^{\text{an}}(B/C)$ and the class of $S$ in this group.

\begin{maintheorem}\label{intro_theorem:second_theorem}
    Let $S$ be a complex bielliptic surface with its Albanese fibration $\pi:S\to C$, and let $\pi_B:B\to C$ be the basic elliptic surface associated to $\pi$. Then
    $$\Sha^{\text{an}}(B/C) \cong 
    \begin{cases}
        (\mathbb{Z}/{2\mathbb{Z}})^2, & \text{if } n=2, \\
        \mathbb{Z}/{3\mathbb{Z}}, & \text{if } n=3, \\
        \mathbb{Z}/{2\mathbb{Z}}, & \text{if } n=4, \\
        \mathbf{0}, & \text{if } n=6,
    \end{cases}$$
    and every class is represented by an algebraic elliptic surface. The class $\eta$ of $S$ in $\Sha^{\text{an}}(B/C)$ corresponds to the Euler class of $\pi$, and hence to the extension class $e(S,\pi).$ Its order is $|H|:$ it is $2$, $3$ and $2$ in types $(a2)$, $(b2)$ and $(c2)$, respectively, and it vanishes in the four Jacobian types.
\end{maintheorem}

This is Theorem\ref{theorem:connecting_morphism_is_an_isomorphism} together with Proposition~\ref{proposition:order_of_Euler_class}. In particular, the order $n$ of the image of the monodromy and the order $|H|$ of the extension class $e(S, \pi)$ together distinguish all the seven types. This establishes the remark of Friedman and Morgan in a quantitative form.

Our second main result is an explicit presentation of the fundamental group $\pi_1(S)$ in generators adapted to the Albanese fibration. The group is generated by four elements $U,V,X,Y$, where the generators $U,V$ form a basis of the fibre group $i_*\pi_1(F)$, and $X,Y$ are lifts of a basis $a,b$ of $\pi_1(C)$ chosen so that $\rho(a)=A_n$ and $\rho(b)=I.$  

\begin{maintheorem}\label{intro_theorem:third_theorem}
    For every complex bielliptic surface $S$, the fundamental group $\pi_1(S)$ is generated by $U,V,X,Y$ subject to 
    $$[U,V]=[Y,U]=[Y,V]=1$$
    together with the relations in the following table, where $[X,Y]=XYX^{-1}Y^{-1}.$

    \begin{table}[H]
    \centering
    \renewcommand{\arraystretch}{1.25}
    \begin{tabular}{|c|c|c|c|}
        \hline
        Type & $XUX^{-1}$ & $XVX^{-1}$ & $[X,Y]$ \\
        \hline
            $(a1)$ & $U^{-1}$ & $V^{-1}$ & $1$ \\
            $(a2)$  & $U^{-1}$ & $V^{-1}$ & $U^{-1}$ \\
            $(b1)$  & $V$ & $U^{-1}V^{-1}$ & $1$ \\
            $(b2)$  & $V$ & $U^{-1}V^{-1}$ & $V$ \\
            $(c1)$  & $V$ & $U^{-1}$ & $1$ \\
            $(c2)$  & $V$ & $U^{-1}$ & $U^{-1}$ \\
            $(d)$   & $V^{-1}$ & $UV$ & $1$ \\
        \hline
    \end{tabular}
    \end{table}
    
    Moreover:
    \begin{itemize}
        \item[(i)] $\langle U,V,Y\rangle \cong \mathbb{Z}^3$ is a normal subgroup of $\pi_1(S)$ and $\pi_1(S) \cong \mathbb{Z}^3 \rtimes_{M} \mathbb{Z}$, where and $X$ acts by $M=
        \begin{pmatrix}
            A_n & [c] \\
            0 & 1
        \end{pmatrix},$ with $[c]=
        \begin{pmatrix}
            c_1 \\
            c_2
        \end{pmatrix}$ given by the relation $[X,Y]=U^{c_1}V^{c_2}.$ In the Jacobian types $[c]=\mathbf{0}$, and $\pi_1(S) \cong \mathbb{Z}^2 \rtimes_{A_n} \mathbb{Z}^2.$
        
        \item[(ii)] $\pi_1(S)$ is an orientable four-dimensional Bieberbach group with translation subgroup $\langle U,V, \allowbreak Y,X^n \rangle \cong \mathbb{Z}^4$ and holonomy group naturally isomorphic to $G/H \cong \mathbb{Z}/{n\mathbb{Z}}.$
    \end{itemize}
\end{maintheorem}

These statements are Theorem~\ref{theorem:presentation_for_Non-Jacobian_types}, Corollary~\ref{corollary:uniform_semi-direct_oroduct} and Proposition~\ref{proposition:identification_with_Bieberbach_groups}. The table makes the two invariants of the Alabanese fibration visible in the presentation. Conjugation by $X$ on $\langle U,V\rangle$ is the monodromy $A_n.$ The commutator $[X,Y]$ is a fibre translation, and it measures the failure of the extension \eqref{intro_equation:first_equation} to split: it is trivial exactly in the Jacobian types by Theorem~\ref{intro_theorem:first_theorem}. The paired types $(a1)/(a2)$, $(b1)/(b2)$ and $(c1)/(c2)$ share their conjugation relations and differ only in the commutator $[X,Y].$

The presentation in Theorem~\ref{intro_theorem:third_theorem} also gives the first integral homology of $S.$ Abelianizing the relations, we obtain $H_1(S,\mathbb{Z}) \cong \pi_1(S)^{\text{ab}} \cong \mathbb{Z}^2\oplus T(S)$, where the torsion subgroup $T(S)$ is $(\mathbb{Z}/{2\mathbb{Z}})^2$, $\mathbb{Z}/{2\mathbb{Z}}$, $\mathbb{Z}/{3\mathbb{Z}}$, $\mathbf{0}$, $\mathbb{Z}/{2\mathbb{Z}}$, $\mathbf{0}$, $\mathbf{0}$ in types $(a1)$, $(a2)$, $(b1)$, $(b2)$, $(c1)$, $(c2)$, $(d)$, respectively (Lemma~\ref{lemma:abelianization_of_fundamental_group} and Proposition~\ref{table:torsion_subgroup_of_first_homology}). This group was computed earlier by Iitaka~\cite{Iit69} and by Serrano~\cite{Ser90}. Our argument is different and we compute $H_1(S,\mathbb{Z})$ directly from the presentation adapted to the Albanese fibration.

The rest of the article is organized as follows. Section~\ref{section:Bagnera--deFranchis_classification} recalls the Bagnera--de Franchis classification. In Section~\ref{section:fundamental_group_exact_seqeunce_and_monodromy}, we compute the monodromy of the Albanese fibration in all seven types. Section~\ref{section:Tate-Shafarevich_group} constructs the basic elliptic surface and computes the analytic Tate--Shafarevich group. In Section~\ref{section:Euler_class_and_extension_class}, we identify the Euler class to the extension class and prove Theorem~\ref{intro_theorem:first_theorem}.
Section~\ref{section:fundamental_group_of_bielliptic_surfaces} computes the fundamental groups of Jacobian and non-Jacobian bielliptic surfaces and identifies these groups as Bieberbach groups, and computes $H_1(S,\mathbb{Z}).$ \\

\subsection*{Acknowledgments} The second author would like to thank Sofia Tirabassi for mathematical discussions. This work was partially supported by SERB (now ANRF) grant SPG/2021/002307.

\subsection*{Use of AI and AI-assisted technologies} During the preparation of this work, the authors used ChatGPT 6 and Gemini Hydrogen for the correctness and revision of the exposition. After using these tools, the authors reviewed and edited the content as needed and take full responsibility for the content of the published article.

%% file: Complex_bielliptic_surfaces.tex
\section{Bagnera--de Franchis Classification of Bielliptic Surfaces} \label{section:Bagnera--deFranchis_classification}
\begin{definition}
    A \textit{\textbf{bielliptic surface}}, also known as \textit{\textbf{hyperelliptic surface}}, is a minimal smooth complex projective surface $S$ of Kodaira dimension zero  with geometric genus $p_g(S)=0$ and irregularity $q(S)=1.$ Such a surface $S$ also satisfies 
$$b_1(S) = 2, \quad b_2(S) = 2,  \quad \chi(\mathcal{O}_S)=0.$$
\end{definition}
The following theorem describes the structure of a bielliptic surface.
\begin{theorem}[{\cite[\S~3, Theorem 4]{BM77}}]\label{theorem:structure_theorem_of_bielliptic_surfaces}
    A bielliptic surface $S$ can be expressed as $S = (E_1 \times E_2)/G$, where $E_1,E_2$ are elliptic curves and $G$ is a finite commutative subgroup scheme of $E_1$, acting on $E_1 \times E_2$ by 
    $$g \cdot (x, y) = (x + g, \sigma(g)(y)), \text{ for } x \in E_1, y\in E_2, g\in G,$$
    for some injective homomorphism $\sigma: G \rightarrow \text{Aut}(E_2).$ Moreover, $S$ has two elliptic fibrations, given by 
    \begin{align*}
        & S=(E_1\times E_2)/G \to C:= E_1/G, \text{ an elliptic curve, } and \\
        & S=(E_1 \times E_2)/G \to E_2/{\sigma(G)} \cong \mathbb{P}^1.
    \end{align*}
    In fact, $C=E_1/G$ is the Albanese variety of the bielliptic surface $S$ with the Albanese morphism $\pi:S\to C.$
\end{theorem}

Theorem \ref{theorem:structure_theorem_of_bielliptic_surfaces}, can be used to compile a list of all possible bielliptic surfaces, leading to the \textit{Bagnera-DeFranchis list}; see Table~\ref{table:Bagnera-deFranchis_list} below. To fix the notation, we briefly sketch the main ideas of the classification. For a detailed proof, one can see \cite[\S~3]{BM77}, \cite[Chapter~12]{Cil20}, or \cite[Chapter~VI]{Bea96}.

Since every automorphism of $E_2$ is the composition of a translation and a group automorphism, after choosing a base point $\mathbf{0}_{E_2} \in E_2,$ $\text{Aut}(E_2)$ becomes a semi-direct product: $$\text{Aut}(E_2) = E_2 \rtimes \text{Aut}(E_2, \mathbf{0}_{E_2}),$$ where $E_2$ is seen as the normal subgroup of translations of $E_2$ and $\text{Aut}(E_2, \mathbf{0}_{E_2})$ is the subgroup of automorphisms of $E_2$ fixing $\mathbf{0}_{E_2}.$ Note that $\sigma(G) \nsubseteq E_2;$ otherwise, ${E_2}/{\sigma(G)}$ would be an elliptic curve, contradicting the fact that ${E_2}/{\sigma(G)}\cong \mathbb{P}^1.$ Moreover, since $G$ is commutative, so is $\sigma(G).$ 

Recall that $\text{Aut}(E_2, \mathbf{0}_{E_2})$ is a finite cyclic group, given by 
\begin{enumerate}[itemsep=0pt, parsep=0pt, topsep=3pt]
    \item[(a)] $\mathbb{Z}/{2\mathbb{Z}},$ generated by the automorphism $y \mapsto -y,$ if $j(E_2) \neq 0, 12^3,$
    \item[(b)] $\mathbb{Z}/{4\mathbb{Z}},$ generated by the automorphism $y \mapsto iy,$ if $j(E_2) = 12^3,$ i.e., if $E_2 = \mathbb{C}/(\mathbb{Z} + i \mathbb{Z}),$
    \item[(c)] $\mathbb{Z}/{6\mathbb{Z}},$ generated by the automorphism $y \mapsto -\omega y,$ $\omega^3=1,$ $\omega \neq 1,$ if $j(E_2) =0,$ i.e., if $E_2 = \mathbb{C}/(\mathbb{Z} + \omega \mathbb{Z});$
\end{enumerate}
see, for example, \cite[Theorem~10.1, pp.~103]{Sil09}, or \cite[Chapter~IV, Corollary~4.7, pp.~321]{Har77}. Now, since $\sigma(G) \nsubseteq E_2$ is commutative, there exists an element $g\in G$ such that $\sigma(g)$ generates the image of the subgroup $\sigma(G)$ in the quotient group $\text{Aut}(E_2)/E_2 \cong \text{Aut}(E_2, \mathbf{0}_{E_2}).$ Again, since $\sigma(g) \notin E_2,$ it has some fixed point. After replacing $\mathbf{0}_{E_2}$ by this fixed point, it follows that $\sigma(G)$ is a direct product: $$\sigma(G) = T \times (\mathbb{Z}/{n\mathbb{Z}}), \qquad n = \text{ $2,$ $3,$ $4,$ or } 6,$$ where $T$ is a group of translations of $E_2,$ and $\mathbb{Z}/{n\mathbb{Z}} = \langle \sigma(g) \rangle.$ 

Since $T$ and $\sigma(g)$ must commute, $T$ must be contained in the subgroup $E_2^{\sigma(g)} = \{y \in E_2: \sigma(g)(y)=y\}$, i.e., every element of $T$ is $\sigma(g)$-invariant. Now, this $\sigma(g)$-invariant subgroup $E_2^{\sigma(g)}$ can be calculated explicitly as follows:
\begin{enumerate}[itemsep=0pt, parsep=0pt, topsep=3pt]
    \item[(a)] If $n=2$, then $\sigma(g) = -1_{E_2}$, so that $E_2^{\sigma(g)} = \text{ker}(2_{E_2})$,
    \item[(b)] If $n=3$, then $E_2= \mathbb{C}/(\mathbb{Z} \oplus \omega \mathbb{Z})$, and $\sigma(g)$ is the automorphism $y \mapsto \omega y$, so that $E_2^{\sigma(g)} = \{0, \pm (1-\omega)/3\}$, 
    \item[(c)] If $n=4$, then $E_2 = \mathbb{C}/(\mathbb{Z} \oplus i \mathbb{Z}).$ and $\sigma(g)$ is the automorphism $y \mapsto i y$, so that $E_2^{\sigma(g)} = \left\{0, \pm (1+i)/2\right\}$,
    \item[(d)] If $n=6$, then $E_2= \mathbb{C}/(\mathbb{Z} \oplus \omega \mathbb{Z})$, and $\sigma(g)$ is the automorphism $y \mapsto -\omega y$, so that $E_2^{\sigma(g)} = \left\{0\right\}.$
\end{enumerate}
Thus, we are led to the \textit{\textbf{Bagnera-de Franchis list}}, see Table~\ref{table:Bagnera-deFranchis_list} below, classifying all possible types of complex bielliptic surfaces according to the isomorphism class of the group $G.$ In every type, $E_1$ is an arbitrary elliptic curve.  

\begin{table}[H]
        \centering
        \begin{tabular}{|c|c|c|c|c|}
            \hline
            Type & $E_2$ & $G$ & Action of $G$ on $E_2$ & $j(E_2)$ \\
            \hline
            $(a1)$ & any $E_2$ & $\mathbb{Z}/{2\mathbb{Z}}$ & $y \mapsto -y$ &  \\
            
            $(a2)$ & any $E_2$ & $(\mathbb{Z}/{2\mathbb{Z}})^2$ & $y \mapsto -y,$ $y\mapsto y+\epsilon$, $\epsilon \in E_2[2]$, $\epsilon \neq \mathbf{0}_{E_2}$ & \\
            
            $(b1)$ & $E_2= \mathbb{C}/({\mathbb{Z} \oplus \omega \mathbb{Z}})$ & $\mathbb{Z}/{3\mathbb{Z}}$ & $y \mapsto \omega y$ & $0$\\
            
            $(b2)$ & $E_2= \mathbb{C}/({\mathbb{Z}\oplus\omega \mathbb{Z}})$ & $(\mathbb{Z}/{3\mathbb{Z}})^2$ & $y \mapsto \omega y,$ $y \mapsto y + (1-\omega)/3$ & $0$\\
            
            $(c1)$ & $E_2 = \mathbb{C}/({\mathbb{Z} \oplus i\mathbb{Z}})$ & $\mathbb{Z}/{4\mathbb{Z}}$ & $y\mapsto iy$ & $1728$\\
            
            $(c2)$ & $E_2 = \mathbb{C}/({\mathbb{Z} \oplus i\mathbb{Z}})$ & $\mathbb{Z}/{4\mathbb{Z}} \times \mathbb{Z}/{2\mathbb{Z}}$ & $y \mapsto iy,$ $y \mapsto y+ (1+i)/2$ & $1728$ \\
            
            $(d)$ & $E_2= \mathbb{C}/({\mathbb{Z} \oplus \omega \mathbb{Z}})$ & $\mathbb{Z}/{6\mathbb{Z}}$ & $y\mapsto -\omega y$ & $0$ \\
            \hline
            \end{tabular}
            \caption{Bagnera-de Franchis list of all possible complex bielliptic surfaces.}
            \label{table:Bagnera-deFranchis_list}
\end{table}

%% file: fundamental_group_exact_sequence_and_monodromy.tex
\section{The Fundamental Group Exact Sequence and Monodromy of the Albanese Fibration} \label{section:fundamental_group_exact_seqeunce_and_monodromy}

\subsection{The fundamental group exact sequence}\label{subsection:fundamental_group_exact_sequence}

Let $S=(E_1 \times E_2)/G$ be a bielliptic surface and let $\pi:S \to C=E_1/G$ be its Albanese fibration. Then $\pi$ is a smooth isotrivial elliptic fibration with each of its fibres isomorphic to $E_2.$

Fix a base point $t_0\in C$, and let $F$ denote the fibre $\pi^{-1}(t_0).$ Then $F$ is an elliptic curve isomorphic to $E_2.$ Choose a base point $s_0\in F$ such that $\pi(s_0)=t_0.$ From $F \xrightarrow{i} S \xrightarrow{\pi} C$, we have the following long exact sequence of homotopy groups 
$$\cdots \to \pi_2(C, t_0) \to \pi_1(F, s_0) \xrightarrow{i_*} \pi_1(S, s_0) \xrightarrow{\pi_*} \pi_1(C, t_0) \rightarrow \pi_0(F, s_0) \to \cdots,$$
where $i$ is the inclusion of the fibre $F$ into the surface $S.$ Since $C$ is an elliptic curve, its universal cover $\mathbb{C}$ is contractible, so $\pi_2(C,t_0)=\mathbf{1}$ \cite[\S~4.1, Proposition~4.1, p.~342]{Hat02}. Again, since $F$ is connected, $\pi_0(F,s_0)$ is trivial. Hence the above long exact sequence gives the following short exact sequence:
\begin{equation}\label{equation:fundamental_group_exact_sequence}
    \mathbf{1} \rightarrow \pi_1(F,s_0) \xrightarrow{i_*} \pi_1(S, s_0) \xrightarrow{\pi_*} \pi_1(C, t_0) \rightarrow \mathbf{1}.
\end{equation}
Conjugation by any lift $\tilde{\gamma} \in \pi_1(S,s_0)$ of $\gamma \in \pi_1(C, t_0)$ defines an automorphism $\rho_{\gamma}:\pi_1(F, s_0) \to \pi_1(F, s_0)$ of $\pi_1(F, s_0)$, which for any $\beta \in \pi_1(F, s_0)$, is given by 
$$i_*(\rho_{\gamma}(\beta)) = \tilde{\gamma}\cdot  i_*(\beta) \cdot {\tilde{\gamma}}^{-1}.$$
The existence of an element $\rho_{\gamma}(\beta)\in \pi_1(F, s_0)$ follows from the fact that $\tilde{\gamma}\cdot  i_*(\beta) \cdot {\tilde{\gamma}}^{-1} \in \text{ker}(\pi_*) = \text{im}(i_*)$, and that $\rho_{\gamma}(\beta)$ is well-defined follows from the fact that $i_*$ is injective. Further, since $\pi_1(F,s_0)\cong \mathbb{Z}^2$ is abelian, the automorphism $\rho_{\gamma}:\pi_1(F, s_0) \to \pi_1(F, s_0)$ does not depend on the choice of the lift $\tilde{\gamma}$ of $\gamma\in \pi_1(C,t_0).$ Thus, we have a group homomorphism 
$$\rho: \pi_1(C, t_0)\to \text{Aut}(\pi_1(F, s_0)) \cong \text{GL}(2, \mathbb{Z}),$$
known as the \textit{\textbf{monodromy representation}} of the Albanese fibration $\pi:S\to C.$

Since $\pi_1(F) \cong \mathbb{Z}^2$ is abelian, the above short exact sequence~\eqref{equation:fundamental_group_exact_sequence} for $\pi_1(S)$ determines a group extension. Regarding $\pi_1(F,s_0)$ as a $\pi_1(C,t_0)$-module via the monodromy $\rho$, the extension \eqref{equation:fundamental_group_exact_sequence} determines a class 
$$e(S,\pi)\in H^2\big(\pi_1(C,t_0),\,\pi_1(F,s_0)\big),$$
and $e(S,\pi)=0$ if and only if \eqref{equation:fundamental_group_exact_sequence} splits \cite[Chapter~IV, Theorem~3.12]{Bro82}. Following Friedman and Morgan \cite[Chapter~II, \S7.6, p.~210]{FM94}, we call $e(S,\pi)$ the \emph{\textbf{extension class}} of $\pi$. Further, they observe that the seven types of bielliptic surfaces are distinguished by the possible orders of the image of the monodromy $\rho$ and the extension class $e(S,\pi)$ \cite[Chapter~II, \S7.6, p.~216]{FM94}.

\subsection{The monodromy representation} \label{subsection:monodormy_computation}

Write $E_i = \mathbb{C}/\Lambda_i$, $i=1,2.$ Then the action of $G$ on $E_1\times E_2$ can be written as 
$$g\cdot (x,y) = (x+g, \sigma(g)(y)), \quad \sigma(g)(y) = a_gy+b_g,$$
where $b_g\in E_2$ and $a_g \in \mathbb{C}^*$ satisfy $a_g \Lambda_2 = \Lambda_2.$

\begin{proposition} \label{proposition:monodromy_factors_through_G}
    Let $q:E_1 \to C=E_1/G$ be the quotient map and choose $x_0 \in q^{-1}(t_0).$ Let $p:E_1\times E_2 \to (E_1\times E_2)/G$ be the quotient map and $y_0\in E_2$ be the unique point with $p(x_0,y_0)=s_0.$ For $[\gamma] \in \pi_1(C, t_0)$, let $\theta([\gamma]) \in G$ be the element for which the lift of $\gamma$ through $q$ starting at $x_0$ ends at $x_0+\theta([\gamma]).$ Identifying the fibre $F=\pi^{-1}(t_0)$ with $E_2$ by $y\mapsto p(x_0, y)$ and $\pi_1(E_2, y_0)$ with $\Lambda_2$, the monodromy representation $\rho$ is given by 
\begin{equation}\label{equation:monodromy formula}
        \rho([\gamma])(\lambda) = a_{\theta([\gamma])} \lambda, \quad \lambda \in \Lambda_2.
    \end{equation}
    We read the products of paths in traversal order.
\end{proposition}
\begin{proof}
    Consider the following commutative diagram 
    \begin{equation}\label{diagram:first_commutative_diagram}
        \begin{tikzcd}[row sep=large]
        E_1 \times E_2 \arrow[d, "pr_1"] \arrow[r, "p"] & S= (E_1\times E_2)/G \arrow[d, "\pi"]\\
        E_1 \arrow[r, "q"] & C=E_1/G.
    \end{tikzcd}
    \end{equation}
    Note that both the horizontal maps are topological coverings. Indeed, $G$ acts freely on $E_1$ by translations, hence it acts freely  on $E_1 \times E_2.$ A free action of a finite group on a manifold gives a covering by taking neighborhoods disjoint from their non-identity translates. For the covering space construction, see \cite[\S~1.3, Proposition~1.40, pp.~72]{Hat02}. Further, since $E_1$ and $E_1 \times E_2$ are connected, the coverings are normal with the Galois group $G.$ 

    Let $[\gamma] \in \pi_1(C, t_0)$ and $\alpha$ be a loop at $s_0$ whose class lifts $[\gamma]$ under $\pi_*.$ We may take $\gamma=\pi\circ\alpha$ as a representative of its class. Let $\widetilde{\alpha}$ be the lift of $\alpha$ through $p$ starting at $(x_0,y_0).$ Since $\alpha$ is a loop based at $s_0=p(x_0,y_0)$, the endpoint of $\widetilde{\alpha}$ is $g\cdot(x_0,y_0)$ for a unique $g\in G.$ By commutativity of the above diagram~\eqref{diagram:first_commutative_diagram}, $\text{pr}_1\circ\widetilde{\alpha}$ is the lift of $\gamma$ through $q$ starting at $x_0$ It ends at $x_0+g$, so $g=\theta([\gamma]).$

    Now let $\beta$ be a loop in $E_2$ based at $y_0.$ Take $\widetilde{\beta}$ be the loop in $E_1\times E_2$ based at $(x_0,y_0)$, given by  $\widetilde{\beta}(t)=(x_0,\beta(t)).$ Then $p\circ\widetilde{\beta}$ is the corresponding loop in $F.$ The lift of $\alpha*(p\circ\widetilde{\beta})*\alpha^{-1}$ through $p$ starting at $(x_0,y_0)$ is
    $$\widetilde{\alpha}*(g\cdot\widetilde{\beta})*\widetilde\alpha^{-1}.$$
    Indeed, the middle segment starts and ends at $g\cdot(x_0,y_0)$ and projects to $p\circ\widetilde{\beta}.$ The reverse of $\widetilde{\alpha}$ then lifts the final segment from that endpoint.

    By exactness of \eqref{equation:fundamental_group_exact_sequence}, the class $[\alpha*(p\circ\widetilde{\beta})*\alpha^{-1}]$ equals $i_*([\beta'])$ for a unique class $[\beta'] \in \pi_1(F,s_0).$ Using the identification $F\cong E_2$, we regard $\beta'$ as a loop in $E_2$ based at $y_0$ Its image in $S$ lifts through $p$ to $t\mapsto(x_0,\beta'(t))$ The two lifted loops represent the same class in $\pi_1(E_1\times E_2,(x_0,y_0))$, since their projections represent the same class and $p_*$ is injective.

    Projecting the two lifted loops to $E_2$, and writing $\eta=\operatorname{pr}_2\circ\widetilde\alpha$, gives
    $$[\beta']=[\,\eta*(\sigma(g)\circ\beta)*\eta^{-1}\,] \quad \text{in }\pi_1(E_2,y_0).$$
    Here $\eta$ is a path from $y_0$ to $\sigma(g)(y_0).$

    Define a loop at $y_0$ by
    $$\beta_g(t)=y_0+a_g\bigl(\beta(t)-y_0\bigr).$$
    Consider the map
    $$H\colon[0,1]\times [0,1] \rightarrow E_2,\qquad H(u,t)=\eta(u)+a_g\bigl(\beta(t)-y_0\bigr).$$
    Its restrictions to $u=0$ and $u=1$ are $\beta_g$ and $\sigma(g)\circ\beta$, respectively. Indeed, $\eta(1)=\sigma(g)(y_0)=a_g y_0+b_g$. Both restrictions $t=0$ and $t=1$ are the path $\eta$. Reading the boundary of the square therefore gives
    $$[\beta_g]=[\eta* (\sigma(g)\circ\beta)*\eta^{-1}] =[\beta'] \qquad\text{in }\pi_1(E_2,y_0).$$

    Let $\lambda \in \Lambda_2$ represents the class $[\beta]\in \pi_1(E_2, y_0)$ under the identification $\pi_1(E_2,y_0) \cong \Lambda_2.$ Then $\beta$ can be written as 
    $$\beta(t) = y_0+(t\lambda + \Lambda_2),$$
    and for $g=\theta([\gamma])$, the preceding argument gives $\rho([\gamma])([\beta])=[\beta_g]$, where
    $$\beta_g(t) = y_0+a_g\bigl(\beta(t)-y_0\bigr) = y_0+(t a_g\lambda+\Lambda_2).$$
    Since $a_g\Lambda_2 = \Lambda_2$, the class $[\beta_g]$ corresponds to $a_g\lambda.$ Thus, under the same identification $\pi_1(E_2,y_0) \cong \Lambda_2$, we have $\rho([\gamma])(\lambda)=a_g\lambda.$
\end{proof}

If $H\subseteq G$ is the subgroup acting on $E_2$ only by translations, the formula~\eqref{equation:monodromy formula} gives $\text{ker}(\rho)=\theta^{-1}(H)$ and $\text{im}(\rho) \cong G/H.$ The latter follows because $E_1$ is path connected: a path from $x_0$ to $x_0+g$ projects to a loop with endpoint element $g$, so $\theta$ is surjective. From the Bagnera-de Franchis list Table~\ref{table:Bagnera-deFranchis_list}, we have the following table: 

\begin{table}[H]
    \centering
    \renewcommand{\arraystretch}{1.25}
    \begin{tabular}{|c|c|c|c|}
        \hline
        Type & $G$ & $H$ & $G/H$ \\
        \hline
            $(a1)$ & $\mathbb{Z}/{2\mathbb{Z}}$ 
                    & $\mathbf{0}$ 
                    & $\mathbb{Z}/{2\mathbb{Z}}$ \\
      
            $(a2)$  & $(\mathbb{Z}/{2\mathbb{Z}})^2$ 
                    & $\mathbb{Z}/{2\mathbb{Z}}$ 
                    & $\mathbb{Z}/{2\mathbb{Z}}$ \\
       
            $(b1)$  & $\mathbb{Z}/{3\mathbb{Z}}$ 
                    & $\mathbf{0}$ 
                    & $\mathbb{Z}/{3\mathbb{Z}}$ \\
        
            $(b2)$  & $(\mathbb{Z}/{3\mathbb{Z}})^2$ 
                    & $\mathbb{Z}/{3\mathbb{Z}}$ 
                    & $\mathbb{Z}/{3\mathbb{Z}}$ \\
       
            $(c1)$  & $\mathbb{Z}/{4\mathbb{Z}}$ 
                    & $\mathbf{0}$ 
                    & $\mathbb{Z}/{4\mathbb{Z}}$ \\
        
            $(c2)$  & $(\mathbb{Z}/{2\mathbb{Z}}) \times (\mathbb{Z}/{4\mathbb{Z}})$ 
                    & $\mathbb{Z}/{2\mathbb{Z}}$ 
                    & $\mathbb{Z}/{4\mathbb{Z}}$ \\
       
            $(d)$   & $\mathbb{Z}/{6\mathbb{Z}}$ 
                    & $\mathbf{0}$ 
                    & $\mathbb{Z}/{6\mathbb{Z}}$ \\
        \hline
    \end{tabular}
    \caption{$H$ and $G/H$ for different bielliptic surfaces.}
    \label{table:subgroup_Scheme_of_G_acting_only_by_translatio_on_E2}
\end{table}

\subsection{Computing monodromy matrices} \label{subsection:monodromy_matrices}
Since the image of the monodromy representation $\rho$ is given by $\text{im}(\rho)\cong G/H$, the formula~\eqref{equation:monodromy formula} reduces the monodromy computation to the induced action of $G/H$ on the fibre lattice $\Lambda_2.$ Write
$$\overline{\theta} :\pi_1(C,t_0)\xrightarrow{ \theta}G\rightarrow G/H$$
for the induced surjection. In each of the seven Bagnera–de Franchis types, the quotient $G/H$ is cyclic of order $n\in\{2,3,4,6\}$, see the Table~\ref{table:subgroup_Scheme_of_G_acting_only_by_translatio_on_E2}. We choose $g\in G$ such that $g+H$ generates $G/H$, and write $A_n$ for the matrix representing multiplication by $a_g$ on $\Lambda_2.$

First choose an ordered basis $a,b$ of $\pi_1(C,t_0)\cong\mathbb{Z}^2$ such that
$$\overline{\theta}(a)=g+H,\qquad \overline{\theta}(b)=0.$$
To obtain such a basis, we apply Smith normal form to the subgroup $\text{ker}(\overline{\theta}) \subset \pi_1(C,t_0).$ Since the quotient $\pi_1(C,t_0)/{\text{ker}(\overline{\theta})} \cong G/H$ is cyclic of order $n$, Smith normal form gives a basis $u,v$ of $\pi_1(C,t_0)$ such that $\text{ker}(\overline{\theta})= \mathbb{Z}(nu) \oplus \mathbb{Z}v.$ So $\overline{\theta} (u)$ generates $G/H$, and $\overline{\theta}(v)=0.$ Choose $r$ with $r\overline{\theta}(u)=g+H.$ Then $\text{gcd}(r,n)=1$, so $a=ru+nv$ is primitive and extends to a basis $a,b_0.$ If $\overline{\theta}(b_0)=k(g+H)$, replacing $b_0$ by $b=b_0-ka$ gives the required basis.

With this choice of basis $a,b$ of $\pi_1(C,t_0)$, for any $s,t\in\mathbb{Z}$, we have $\overline{\theta}(sa+tb)=s(g+H).$ Now, since the scalar $a_h$ is $1$ for every $h\in H$, the monodromy formula~\eqref{equation:monodromy formula} in Proposition~\ref{proposition:monodromy_factors_through_G} gives
$$\rho(a)=A_n,\qquad \rho(b)=I, \qquad \rho(sa+tb)=A_n^{\,s}.$$
The exponent $s$ is read modulo $n.$ We compute the matrix $A_n$ for each of the types as follows:

\begin{itemize}
    \item[(a)] In type $(a1)$, $G\cong\mathbb{Z}/{2\mathbb{Z}}$ and $H=\mathbf{0}.$ In type $(a2)$, $G\cong(\mathbb{Z}/{2\mathbb{Z}})^2$, and $H$ is the order-two subgroup generated by the translation on $E_2.$ In both cases, $G/H \cong \mathbb{Z}/{2\mathbb{Z}}$, and choose $g$ acting by $y\mapsto-y.$ In any ordered basis of $\Lambda_2$, multiplication by $-1$ sends each basis vector to its negative. Hence
    $$A_2=\begin{pmatrix}
            -1 & 0 \\
             0 & -1
        \end{pmatrix},
        \qquad \rho(sa+tb)=A_2^{\,s}.$$
        
    \item[(b)] In type $(b1)$, $G\cong\mathbb{Z}/{3\mathbb{Z}}$ and $H=\mathbf{0}.$ In type $(b2)$, $G\cong(\mathbb{Z}/{3\mathbb{Z}})^2$, and $H$ is the order-three subgroup generated by the translation on $E_2.$ In both cases, $G/H \cong \mathbb{Z}/{3\mathbb{Z}}$, $E_2=\mathbb{C}/(\mathbb{Z}+\omega\mathbb{Z)}$, where $\omega$ is a non-trivial root of unity. Choose $g$ acting by $y\mapsto\omega y.$ With the lattice basis $e_1=1$, $e_2=\omega$, we have 
    \begin{align*}
        \omega e_1 & = \omega = e_2, \text{ and }\\
        \omega e_2 & = \omega^2 = -1-\omega = -e_1-e_2.
    \end{align*}
    Therefore,
    $$A_3=\begin{pmatrix}
            0 & -1\\
            1 & -1
        \end{pmatrix},
        \qquad \rho(sa+tb)=A_3^{\,s}.$$
        
    \item[(c)] In type $(c1)$, $G\cong\mathbb{Z}/{4\mathbb{Z}}$ and $H=\mathbf{0}.$ In type $(c2)$, $G\cong \mathbb{Z}/{4\mathbb{Z}} \times \mathbb{Z}/{2\mathbb{Z}}$, and $H$ is the order-two subgroup generated by the translation on $E_2.$ In both cases, $G/H \cong \mathbb{Z}/{4\mathbb{Z}}$, $E_2=\mathbb{C}/(\mathbb{Z}+i\mathbb{Z})$, and choose $g$ acting by $y\mapsto iy.$ With the lattice basis $e_1=1$, $e_2=i$, we have 
    \begin{align*}
        i e_1 & = i = e_2, \text{ and }\\
        i e_2 & = i^2 = -1 = -e_1.
    \end{align*}
    Therefore,
    $$A_4=\begin{pmatrix}
            0 & -1\\
            1 & 0
        \end{pmatrix},
        \qquad \rho(sa+tb)=A_4^{\,s}.$$

    \item[(d)] In type $(d)$, $G\cong\mathbb{Z}/{6\mathbb{Z}}$ and $H=\mathbf{0}$, so that $G/H \cong \mathbb{Z}/{6\mathbb{Z}}.$ In this case $E_2=\mathbb{C}/(\mathbb{Z}+\omega\mathbb{Z})$ and choose $g$ acting by $y\mapsto-\omega y.$ With the lattice basis $e_1=1$, $e_2=\omega$, we have
    \begin{align*}
        -\omega e_1 & = -\omega = -e_2, \text{ and}\\
        -\omega e_2 & = - \omega^2 = 1+ \omega = e_1+e_2.
    \end{align*} 
    Consequently,
    $$A_6 = \begin{pmatrix}
            0 & 1 \\
            -1 & 1
        \end{pmatrix}, 
        \qquad \rho(sa+tb)=A_6^{\,s}.$$
\end{itemize}

Thus the paired types $(a1),(a2)$, $(b1),(b2)$, and $(c1),(c2)$ have the same monodromy matrices in the chosen bases. In each pair, the additional translation in the second type lies in $H$ and acts trivially on the fibre lattice. Across all seven types, the kernel in the chosen base basis is $\mathbb{Z}(na)\oplus\mathbb {Z}b$, and the image is the cyclic subgroup generated by $A_n.$

We summarize the preceding computations in Table~\ref{table:monodromy_matrices}. In each case, $\rho(sa+tb)=A_n^{\,s}$, where the exponent $s$ is read modulo $n$, where $n=|G/H|.$

\begin{table}[H]
     \centering
     \begin{tabular}{|c|c|c|c|}
     \hline
     Type & $G/H$ & $A_n$ & Order of $A_n$\\
     \hline
      $(a1), (a2)$ & $\mathbb{Z}/2\mathbb{Z}$ 
             & $A_2=\begin{pmatrix}
                        -1 & 0 \\
                        0 & -1
                    \end{pmatrix}$ & $2$
                    \\
    
       $(b1), (b2)$ & $\mathbb{Z}/3\mathbb{Z}$ 
              & $A_3=\begin{pmatrix}
                        0 & -1\\
                         1 & -1
                    \end{pmatrix}$ & $3$
                    \\
    
        $(c1), (c2)$ & $\mathbb{Z}/4\mathbb{Z}$ 
               & $A_4=\begin{pmatrix}
                        0 & -1\\
                        1 & 0
                    \end{pmatrix}$ & $4$
                     \\
       
        $(d)$ & $\mathbb{Z}/6\mathbb{Z}$
              & $A_6 = \begin{pmatrix}
                        0 & 1 \\
                        -1 & 1
                    \end{pmatrix}$ & $6$
                    \\
        \hline
    \end{tabular}
    \caption{Monodromy matrices of the Albanese fibration for the seven different types of bielliptic surfaces.}
    \label{table:monodromy_matrices}
\end{table}

%% file: Tate-Shafarevich_group.tex
\section{Analytic Tate-Shafarevich Group} \label{section:Tate-Shafarevich_group}

\subsection{The basic elliptic surface}\label{subsection:basic_elliptic_surface}
Recall that an \textit{\textbf{elliptic surface}} is a smooth surface $S$ together with a holomorphic map $\pi:S \to C$ onto a curve $C$ such that, for a general point $t\in C$, the fiber $\pi^{-1}(t)$ is an elliptic curve.

Let $\pi:S \to C$ be an elliptic surface and $U\subset C$ be the open subset of $C$ consisting of points $t\in C$ such that $\pi^{-1}(t)$ is scheme theoretically smooth, and let $i:U \to C$ be the inclusion map. There are two fundamental invariants associated to the elliptic surface (\cite[Chapter~I, Definition~3.12, pp.~43-44]{FM94}):
\begin{enumerate}
    \item[(a)] \textit{\textbf{The functional invariant}} $j_S:C \to \mathbb{P}^1$, which is the holomorphic extension of the map that associates to each point $t\in U$ the $j$-invariant of the elliptic curve $\pi^{-1}(t).$ 
    \item[(b)] \textit{\textbf{The homological invariant}}, which is the sheaf $\mathcal{G}_S=i_*\left((\mathcal{R}^1\pi_* \mathbb{Z}_S)\mid _U\right)$ on $C$ with its natural orientation. Here the sheaf $(\mathcal{R}^1\pi_* \mathbb{Z}_S)\mid _U$ is a locally constant sheaf, and its holonomy based at $t_0\in U$ is the monodromy representation $\rho:\pi_1(U,t_0) \to \text{Aut}^{+}\left(H^1(\pi^{-1}(t_0), \mathbb{Z})\right) \cong SL(2, \mathbb{Z}).$
\end{enumerate}

\begin{remark}\label{remark:topological_monodormy_and_cohomological_monodromy_are_same}
    Let $S$ be a bielliptic surface and $\pi:S\to C$ be its Albanese fibration. Since $\pi$ is smooth, $U=C.$ Let $F=\pi^{-1}(t_0)$ and choose $s_0\in F.$ With the path convention of Section~\ref{subsection:monodormy_computation}, we take the left monodromy action on $H^1(F, \mathbb{Z})$ to be continuation along loops. The canonical isomorphism $\pi_1(F, s_0) \cong H_1(F, \mathbb{Z})$, followed by Poincar\'e duality for the complex orientation of $F$, identifies the conjugation action of Section~\ref{subsection:fundamental_group_exact_sequence} with this cohomological monodromy.
\end{remark}

\begin{definition}[{\cite[Chapter~I, Definition~3.15, p.~46]{FM94}}]
    The \textit{\textbf{basic elliptic surface}} associated to $\pi$ is an elliptic surface $J(S)\to C$ with a section which has the same functional invariant $j_S$ and homological invariant $\mathcal{G}_S$ as $S.$
\end{definition}

By \cite[Chapter~I, Theorem~3.14(iii), pp.~46]{FM94}, the basic elliptic surface $J(S)\to C$ exists and it is unique up to a fibre-preserving isomorphism. Again, by the remark after \cite[Chapter~I, Definition~3.15, pp.~46]{FM94}, $S$ is isomorphic to its basic elliptic surface $J(S)$ if and only if $S$ has a section. Further, if $S$ is algebraic, then $J(S)$ is the relative Jacobian $\text{Pic}^0(S/C)$ \cite[Chapter~I, pp.~46]{FM94}.

If $\pi$ has no singular fibres, then the functional invariant $j_S$ is constant, and all fibres of 
$\pi$ are isomorphic to the same elliptic curve. In this case, the homological invariant $\mathcal{G}_S=R^1\pi_*\mathbb{Z}_S$ is the local system determined by the monodromy representation $\rho:\pi_1(C,t_0)\to\mathrm{SL}(2,\mathbb{Z})$, whose image is a finite cyclic group \cite[Chapter~I, p.~88]{FM94}.

\begin{proposition} \label{proposition:basic_elliptic_surface_of_a_bielliptic_surface}
    Let $S=(E_1 \times E_2)/G$ be a bielliptic surface and $\pi:S \to C=E_1/G$ be its Albanese fibration. Fix the origin $\mathbf{0}_{E_2}$ of $E_2$ and write the action of $G$ on $E_1 \times E_2$ as 
    $$g\cdot(x,y) =(x+g, \sigma(g)(y)), \qquad \sigma(g) = \tau_{\sigma(g)(\mathbf{0}_{E_2})} \circ \alpha_{g},$$
    where, for any $a\in E_2$, $\tau_a$ denotes the translation by $a$, and $\alpha_g \in \text{Aut}(E_2, \mathbf{0}_{E_2})$ is the linear part of the automorphism $\sigma(g).$
    Let $B$ be the quotient of $E_1\times E_2$ by the action 
    $$g\cdot (x,y)=(x+g, \alpha_{g}(y)),$$
    and let $\pi_B:B \to C$ be the morphism induced by the first projection. Then $\pi_B:B\to C$ is the basic elliptic surface associated with $\pi.$ Further, the map $x\mapsto(x,\mathbf{0}_{E_2})$ descends to a section of $\pi_B.$
\end{proposition}
\begin{proof}
    Taking linear parts respects composition, so $\alpha_{g+h}=\alpha_g\circ\alpha_h$. Thus the formula $g\cdot(x,y)=(x+g,\alpha_g(y))$ defines an action of $G$ on $E_1\times E_2$.
    Also the action is free. Now, since $E_1\times E_2$ is projective, the quotient $B=(E_1\times E_2)/G$ exists, and the quotient morphism $E_1\times E_2\to B$ is finite \'etale by \cite[Chapter~II, \S~7, Theorem, p.~66 and the remark on p.~69]{Mum74}. Further, the projection onto the first factor $pr_1:E_1 \times E_2 \to E_1$ is $G$-equivariant, and therefore induces a morphism $\pi_B:(E_1\times E_2)/G \to E_1/G.$

    Since $\alpha_g(\mathbf{0}_{E_2})=\mathbf{0}_{E_2}$ for every $g\in G$, the map $x\mapsto(x,\mathbf{0}_{E_2})$ is $G$-equivariant. It descends to a morphism 
    $$s_B\colon C \rightarrow B,\qquad [x]\mapsto[x,\mathbf{0}_{E_2}],$$
    and the identity $\pi_B\circ s_B=\operatorname{id}_C$ shows that $s_B$ is a section.

    Note that $\pi_B$ is smooth and that each fibre is isomorphic to $E_2$. The same is true of $\pi$, so the functional invariants of $B$ and $S$ are both constant with value $j(E_2).$

    Let $q:E_1\to C=E_1/G$ be the quotient map. To compare the homological invariants, fix a base point $t_0\in C$ and a lift $x_0\in E_1$ of $t_0.$ The point $x_0$ identifies the fibres of $\pi$ and $\pi_B$ over $t_0$ with $E_2$. For a loop $\gamma$ in $C$ based at $t_0$, let $g=\theta([\gamma])$, which is determined by lifting $\gamma$ through $q\colon E_1\to C$ (see Proposition~\ref{proposition:monodromy_factors_through_G}). By the computation in Section~\ref{subsection:monodormy_computation}, the monodromy on the fibre fundamental group is induced by the linear part of the action of $g$ on $E_2.$ This linear part is $\alpha_g$ for both $\pi$ and $\pi_B$, so the two actions on $\pi_1(E_2)$ agree. By Remark~\ref{remark:topological_monodormy_and_cohomological_monodromy_are_same}, the induced monodromy actions on $H^1(E_2,\mathbb{Z})$ also agree. Since the fibre identifications with $E_2$ are holomorphic and preserve the complex orientation, the two fibrations have the same oriented homological invariant. 
    
    Therefore $\pi_B$ has a section and has the same functional and oriented homological invariants as $\pi$; hence, $B\cong J(S)$ over $C$.
\end{proof}

\subsection{The analytic Tate-Shafarevich group}\label{subsection:analytic_Tate-Shafarevich_group}

Let $\pi_B:B\to C$ be an elliptic surface with a section $\Sigma.$

\begin{definition}[{\cite[Chapter~I, Definition~5.1, p.~75]{FM94}}]
    The \emph{\textbf{analytic Tate--Shafarevich group}} $\Sha^{\mathrm{an}}(B/C)$ of $\pi_B\colon B\to C$ is the set of isomorphism classes of pairs $(S,\psi)$, where $S\to C$ is an elliptic surface without multiple fibres and $\psi:J(S)\to B$ is an isomorphism over $C$. Two pairs $(S,\psi)$ and $(S',\psi')$ are \emph{isomorphic} if there is an isomorphism $f\colon S\to S'$ over $C$ such that  $\psi'\circ f_*=\tau\circ\psi$, where $f_*\colon J(S)\to J(S')$ is the induced isomorphism and $\tau$ is translation by a section of $\pi_B$.
\end{definition}

Thus $\Sha^{\mathrm{an}}(B/C)$ classifies the elliptic surfaces over $C$ without multiple fibres whose 
basic elliptic surface is $B.$

The following fact gives another characterization of $\Sha^{\text{an}}(B/C).$
\begin{fact}[{\cite[Chapter~I, Lemma~5.2, pp.~75]{FM94}}] \label{fact:another_characterization_of_Tate-Shafarevich_group}
    Let $S\to C$ be an elliptic surface without multiple fibres. Suppose there is an open cover $\{U_i\}_i$ of $C$ such that, for every $i$, there is an isomorphism $\phi:S|_{U_i} \to B|_{U_i}$ with the property that, for every pair of indices $i,j$, on $U_i\cap U_j$, $\phi_i\circ \phi_j^{-1}$ is given by translation in the fibres. Then $\phi_i$ describes an isomorphism $\psi:J(S) \to B$, well-defined up to a translation, so that $(S, \psi) \in \Sha^{\text{an}}(B/C).$ Conversely, every element of $\Sha^{\text{an}}(B/C)$ arises in this way.
\end{fact}

Let $\mathcal{B}$ be the sheaf of local holomorphic sections of $\pi_B:B\to C.$ It is a sheaf of abelian groups, with the given section $\Sigma$ as zero section \cite[Chapter~I, Definition~5.4, p.~77]{FM94}. The group law on $\mathcal{B}$ is given by addition in the fibres with respect to the zero section.

By \cite[Chapter~I, Proposition~5.5, p.~77]{FM94}, there is a canonical bijection $$\Sha^{\text{an}}(B/C) \simeq H^1(C, \mathcal{B})$$ 
sending the isomorphism class of $B$ to the zero element of $H^1(C, \mathcal{B}).$ The bijection is described as follows. Given $(S,\psi)\in \Sha^{\text{an}}(B/C)$ and $\{(U_i, \psi_i)\}_i$ as in Fact \ref{fact:another_characterization_of_Tate-Shafarevich_group}, let $\xi_{ij} = \phi_i \circ \phi^{-1}_j\left(\Sigma\mid_{U_i \cap U_j}\right) \in H^0(U_i\cap U_j, \mathcal{B}).$ Then $\{\xi_{ij}\}$ is a cocyle, and its class written $\delta(S,B)$ (\cite[Chapter~I, Definition~5.6, pp.~78]{FM94}), is the image of $(S,\psi).$

In particular, $\delta(S, B)=0$ in $\Sha^{\text{an}}(B/C)$ if and only if the elliptic surfaces $S\to C$ and $B\to C$ are isomorphic, hence, 
\begin{equation}\label{equation:existence_of_holomorphic_section_in_terms_of_Tate-Shafarevich_group}
    \delta(S,B)=0 \text{ in } \Sha^{\text{an}}(B/C) \quad \Longleftrightarrow \quad S\to C \text{ has a holomorphic section.}
\end{equation}

\subsection{The line bundle \textit{L}}\label{subsection:the_line_bundle_L}

For an elliptic surface $\pi:S\to C$, the coherent sheaf $\mathcal{R}^1\pi_*\mathcal{O}_S$ is a line bundle on $C$, and if $B$ is the basic elliptic surface associated to $S$, then $\mathcal{R}^1\pi_*\mathcal{O}_S$ and $\mathcal{R}^1\pi_*\mathcal{O}_B$ are isomorphic \cite[Chapter~I, Lemma~3.17, pp.~47-48]{FM94}. Put $L= (\mathcal{R}^1\pi_*\mathcal{O}_S)^{-1}$, the dual of the line bundle $\mathcal{R}^1\pi_*\mathcal{O}_S.$ Then $\text{deg}(L)= \chi(\mathcal{O}_S) \geq 0$, and $\text{deg}(L)=0$ if and only if every fibre has smooth reduction, if and only if $L$ is torsion of order $1$, $2$, $3$, $4$, or $6$ \cite[Chapter~I, Lemma~3.18, pp.~48]{FM94}. Further, if $\pi$ has no singular fibres, then the order of the line bundle $L$ equals the order of the image of the monodormy representation of $\pi$ \cite[Chapter~I, Lemma~5.24, pp.~88]{FM94}.

\subsection{Coinvariants of the monodromy representation}\label{subsection:group_of_invariants_of_monodromy}

Let $\pi_B:B\to C$ be an elliptic surface with a section $\Sigma$, and $\mathcal{B}$ be the sheaf of local holomorphic section of $\pi$ as in the Section~\ref{subsection:analytic_Tate-Shafarevich_group}. Let $\mathcal{J} \subset \mathcal{B}$ be the subsheaf of local holomorphic sections of $\pi_B$ through the identity components of the reducible fibres \cite[Chapter~I, Definition~5.15, p.~82]{FM94}. Then, by construction, $\mathcal{B}/\mathcal{J}$ is a skyscraper sheaf supported at the points of $C$ corresponding to reducible fibres, and there is an exact sequence 
$$\mathbf{0} \to \mathcal{R}^1(\pi_B)_*\mathbb{Z}_B \to \mathcal{R}^1(\pi_B)_*\mathcal{O}_B \to \mathcal{J} \to \mathbf{0}$$
(\cite[Chapter~I, p.~82]{FM94}). If $\pi_B$ has no singular fibers, then $\mathcal{B} = \mathcal{J}= \mathcal{R}^1(\pi_B)_*\mathcal{O}_B/\mathcal{R}^1(\pi_B)_*\mathbb{Z}_B$ and $\mathcal{G}_B=\mathcal{R}^1(\pi_B)_*\mathbb{Z}_B$ (\cite[Chapter~I, \S~1.5.4, pp.~88]{FM94}). Setting $L^{-1}=\mathcal{R}^1(\pi_B)_*\mathcal{O}_B$ the above short exact sequence becomes
\begin{equation}\label{equation:exact_sequence_of_sheaf_of_holomorphic_sections}
    \mathbf{0} \to \mathcal{R}^1(\pi_B)_*\mathbb{Z}_B \to L^{-1} \to \mathcal{J} \to \mathbf{0},
\end{equation}
and its long exact cohomology sequence gives the following exact sequence 
\begin{equation}\label{equation:exact_sequence_to_compute_Tate-Shafarevich_group}
    H^1(C, L^{-1}) \to H^1(C, \mathcal{J}) \xrightarrow{c} H^2(C, \mathcal{G}_B) \to H^2\left(C,L^{-1}\right)=\mathbf{0}
\end{equation}
\cite[Chapter~I, Lemma~5.17(ii), pp.~83]{FM94}. Here $H^2\left(C,L^{-1}\right)=\mathbf{0}$ because $L^{-1}$ is a coherent sheaf on a curve. The following result describes the group $H^2(C, \mathcal{G}_B)$:
\begin{fact}[{\cite[Chapter~I, Lemma~5.18, pp.~84]{FM94}}]\label{fact:coinvariant_group}
    Let $U\subset C$ be the open subset of regular values of $\pi_B.$ If $\rho:\pi_1(U,t) \to \text{SL}(2,\mathbb{Z})$ is the monodromy representation associated to $\pi_B:B\to C$, then $H^2(C, \mathcal{G}_B)$ is naturally isomorphic to the \textit{\textbf{group of coinvariants}} $(\mathbb{Z}^2)_{\rho}$ of $\rho$, i.e., the group $\mathbb{Z}^2$ modulo the subgroup generated by all the elements of the form $\rho(\gamma)(v)-v$, where $\gamma \in \pi_1(U,t)$ and $v\in \mathbb{Z}^2.$
\end{fact}

The following is the table \cite[Chapter~I, Lemma~5.25, p.88]{FM94}, which is left there as an exercise.

\begin{lemma}\label{lemma:group_of_coinvariants}
    If $\pi_B:B\to C$ has no singular fibres, and if $n$ is the order of the line bundle $L=(\mathcal{R}^1(\pi_B)_*\mathcal{O}_B)^{-1}$ on $C$, then 
    $$H^2(C, \mathcal{G}_B) \cong 
    \begin{cases}
        \mathbb{Z}^2, & \text{if $n=1$,} \\
        (\mathbb{Z}/{2\mathbb{Z}})^2 & \text{if $n=2$,} \\
        \mathbb{Z}/{3\mathbb{Z}}, & \text{if $n=3$,} \\
        \mathbb{Z}/{2\mathbb{Z}}, &  \text{if $n=4$,} \\
        \mathbf{0}, & \text{if $n=6.$}
    \end{cases}$$
\end{lemma}
\begin{proof}
    Let $\pi_B:B \to C$ has no singular fibres. Then by \cite[Chapter~I, Proposition~4.5, pp.~62-63]{FM94}, the line bundle $L$ has order $1$, $2$, $3$, $4$, or $6.$ Further, by \cite[Chapter~I, Lemma~5.24, p.~88]{FM94}, the image of the monodormy representation $\rho:\pi_1(C) \to \text{SL}(2,\mathbb{Z})$ is cyclic of order $n$, where $n$ is the order of the line bundle $L.$ Let $T\in \text{SL}(2,\mathbb{Z})$ be a generator. Then the possible orders of $T$ are $1,2,3,4,$ and $6.$

    By Fact~\ref{fact:coinvariant_group}, $H^2(C, \mathcal{G}_B)$ is isomorphic to the group $\mathbb{Z}^2$ modulo the subgroup generated by all elements of the form $(T^k-I_2)v$ for $v\in \mathbb{Z}^2.$ Here we consider the elements of $\mathbb{Z}^2$ as $2\times 1$ matrices with integer entries. Now, since $T^k-I_2=(T-I_2)(I_2+T+\cdots+T^{k-1})$ for $k\geq 1$, it immediately follows that
    $$H^2(C, \mathcal{G}_B) \cong \mathbb{Z}^2/(T-I_2)\mathbb{Z}^2.$$
    
     Since $T^n=I_2$, $T$ is diagonalizable over $\mathbb{C}$ with eigen values $\lambda$ and $\lambda^{-1}$, and the order of $T$ is the order of $\lambda$ in $\mathbb{C}^*.$  If $n=1$, then $T=I_2$ and the quotient is $\mathbb Z^2$. If $n=2$, then $\lambda=-1$, so $T=-I_2$, and the quotient is $(\mathbb{Z}/{2\mathbb{Z}})^2$.

    If $n=3$, $4$, or $6$, then $\lambda$ is a primitive $n$-th root of unity, and the characteristic polynomial of $T$ is $(x-\lambda)(x-\lambda^{-1})=\Phi_n(x)$, the cyclotomic polynomial. Since $1$ is not an eigenvalue of $T$, the lattice index formula gives  
    $$\left|\mathbb{Z}^2/(T-I_2)\mathbb{Z}^2\right| = \left|\text{det}(T-I_2)\right|= \left|\text{det}(I_2-T)\right|=\Phi_n(1) = 
    \begin{cases}
        3, &\text{if $n=3$ } \left(\Phi_3(x)=x^2+x+1\right), \\
        2, &\text{if $n=4$ } \left(\Phi_4(x)=x^2+1\right), \\
        1, &\text{if $n=6$ } \left(\Phi_6(x)=x^2-x+1\right).
    \end{cases}$$
    Finally, a group of prime order is cyclic, so the quotient is $\mathbb{Z}/{3\mathbb{Z}}$ for $n=3$, $\mathbb{Z}/{2\mathbb{Z}}$ for $n=4$, and trivial for $n=6$.
\end{proof}

\subsection{Analytic Tate-Shafarevich group associated to the Albanese fibration of a complex bielliptic surface} \label{subsection:analytic_Tate-Shafarevich_group_of_bielliptic_surfaces}

\begin{lemma}\label{lemma:first_cohomology_vanishes}
    Let $S$ be a bielliptic surface with Albanese fibration $\pi:S\to C$, and let $\pi_B:B\to C$ be the associated basic elliptic surface. Set $L^{-1}=\mathcal{R}^1(\pi_B)_*\mathcal{O}_B$. Then $$H^1\left(C,L^{-1}\right)=\mathbf{0}.$$
\end{lemma}
\begin{proof}
     As discussed in Section~\ref{subsection:the_line_bundle_L}, $\text{deg}(L)=\chi(\mathcal{O}_S)=0$, and the order of $L$ is equal to the order of the image of the monodromy representation $\rho:\pi_1(C)\to \text{SL}(2, \mathbb{Z}).$ The fibrations $\pi$ and $\pi_B$ have the same homological invariants, so their monodromy images have the same order. By Table~\ref{table:monodromy_matrices}, the possible orders for $L$ are $2$, $3$, $4$, or $6.$ Thus $L$ is a non-trivial torsion line bundle of degree $0.$

     By \cite[Chapter~IV, Lemma~1.2, pp.~295]{Har77}, a non-trivial line bundle of degree $0$ on a smooth projective curve has no non-zero global sections. Hence $H^0(C,L)=\mathbf{0}.$ Now, since the base curve $C$ is an elliptic curve, its canonical line bundle is trivial, $K_C \cong \mathcal{O}_C$, and then Serre duality gives 
     $$H^1\left(C,L^{-1}\right)^{\vee} \cong H^0(C, K_C \otimes L) \cong H^0(C,L)=\mathbf{0}.$$
\end{proof}

\begin{theorem}\label{theorem:connecting_morphism_is_an_isomorphism}
    Let $S$ be a bielliptic surface with Albanese fibration $\pi:S\to C$, and let $\pi_B:B\to C$ be the associated basic elliptic surface. Let $n$ be the order the image of the monodromy of $\pi$. Then 
    $$\Sha^{\text{an}}(B/C) \cong H^1(C, \mathcal{B}) \xrightarrow[\sim]{c} H^2(C, \mathcal{G}_B) \cong \begin{cases}
        (\mathbb{Z}/{2\mathbb{Z}})^2, & \text{if $n=2$,} \\
        \mathbb{Z}/{3\mathbb{Z}}, & \text{if $n=3$,} \\
        \mathbb{Z}/{2\mathbb{Z}}, & \text{if $n=4$,} \\
        \mathbf{0}, & \text{if $n=6$.}
    \end{cases}$$
    Moreover, every class in $\Sha^{\text{an}}(B/C)$ is represented by an algebraic elliptic surface.
\end{theorem}
\begin{proof}
    The first isomorphism follows from \cite[Chapter~I, Proposition~5.5, pp.~77]{FM94}. 

    Since $\pi_B$ is smooth, the sheaf $\mathcal{J}$ of local holomorphic sections through the identity components of the fibres coincides with the sheaf $\mathcal{B}$ of local holomorphic sections of $\pi_B$. Thus \eqref{equation:exact_sequence_to_compute_Tate-Shafarevich_group} gives the exact sequence
    $$H^1 \left(C,L^{-1}\right) \to H^1(C, \mathcal{J}) \xrightarrow{c} H^2(C, \mathcal{G}_B)  \to \mathbf{0}.$$ 
    By the preceding Lemma~\ref{lemma:first_cohomology_vanishes}, $H^1 \left(C,L^{-1}\right)=\mathbf{0}.$ Hence the coboundary map $c$ is an isomorphism. 
    
    The fibrations $\pi$ and $\pi_B$ have the same homological invariants, so their monodromy images have the same order $n$. Now, since $\pi_B$ has no singular fibres, Lemma~\ref{lemma:group_of_coinvariants}, together with Table~\ref{table:monodromy_matrices}, gives the stated groups.

    In particular, $H^1(C,\mathcal{B})$ is finite, so every class has finite order, and then by \cite[Chapter~I, Proposition~5.21, pp.~86]{FM94}, every such class is represented by an algebraic elliptic surface.
\end{proof}

%% file: Euler_Class.tex
\section{The Euler Class and Extension of Sections}\label{section:Euler_class_and_extension_class}
\subsection{Euler class}\label{subsection:Euler_class}

Let $\pi:S\to C$ be an elliptic surface without singular fibres, and $\pi_B:B\to C$ be its basic elliptic surface. Let $\mathcal{B}$ be the sheaf of local holomorphic sections of $\pi_B.$ Let us recall the short exact sequence 
$$\mathbf{0} \to \mathcal{G}_B \to L^{-1} \to \mathcal{B} \to \mathbf{0}$$
from \eqref{equation:exact_sequence_of_sheaf_of_holomorphic_sections}, where $\mathcal{G}_B = \mathcal{R}^1 (\pi_B)_* \mathbb{Z}_B$ is the homological invariant of $\pi_B$, and $L^{-1}=\mathcal{R}^1 (\pi_B)_* \mathcal{O}_B.$ We have the connecting homomorphism $c:H^1(C, \mathcal{B}) \to H^2(C, \mathcal{G}_B)$ from \eqref{equation:exact_sequence_to_compute_Tate-Shafarevich_group}, which is surjective since $H^2 \left(C, L^{-1}\right)=0.$ 

Following \cite[Chapter~I, pp.~89]{FM94}, the \textit{Euler class} of the fibre bundle $\pi:S\to C$ is the image of the generator of $H^0(C, \mathcal{R}^2\pi_* \mathbb{Z}_S) \cong \mathbb{Z}$ determined by the complex orientations of the fibres of $\pi$, under the differential $d_2 : H^0(C, \mathcal{R}^2\pi_* \mathbb{Z}_S) \to H^2(C, \mathcal{R}^1\pi_*\mathbb{Z}_S)$ of the Leray spectral sequence for $\pi$ with integral coefficients. Now, since $\pi:S\to C$ has no singular fibres, by \cite[Chapter~I, proof of Lemma~5.19, pp.~85]{FM94}, we can identify $\mathcal{R}^1\pi_*\mathbb{Z}_S$ with $\mathcal{G}_B = \mathcal{R}^1(\pi_B)_*\mathbb{Z}_B$, so that the Euler class of the fibre bundle $\pi:S\to C$ also lies in $H^2(C, \mathcal{G}_B).$ 

Let $\eta \in H^1(C, \mathcal{B})$ correspond to the class $\delta(S,B)$ of $\pi:S\to C$ in $\Sha^{\mathrm{an}}(B/C)$ under the identification $\Sha^{\text{an}}(B/C)\cong H^1(C,\mathcal{B}).$ Then by \cite[Chapter~I, Lemma~5.26, pp.~89]{FM94} $c(\eta)\in H^2(C, \mathcal{G}_B)$ is the Euler class of the fibre bundle $S\to C.$ As a consequence, $c(\eta)$ is the obstruction to finding a topological section of $\pi$ \cite[Chapter~I, pp.~91, discussion following Lemma~5.26]{FM94}. In particular, 
\begin{equation} \label{equation:vanishing_of_euler_class_and_existence_of_topological_section}
    c(\eta) = 0 \quad \Longleftrightarrow \quad \pi:S \to C \text{ has a topological section.} 
\end{equation}

\subsection{Identifying the fundamental group extension class with the Euler class} \label{subsection:identifying_the_fundamental_group_extension_class_with_the_Euler_class}

Let $S=(E_1 \times E_2)/C$ be a bielliptic surface with its Albanese fibration $\pi:S \to C=E_1/G.$ Fix a base point $t_0.$ Let $F=\pi^{-1}(t_0)$ and choose $s_0\in F.$ As discussed in Section~\ref{section:fundamental_group_exact_seqeunce_and_monodromy}, the short exact sequence \eqref{equation:fundamental_group_exact_sequence} for $\pi_1(S,s_0)$ defines a group extension, and there is a corresponding extension class $e(S,\pi) \in H^2(\pi_1(C,t_0), \pi_1(F,s_0))$, where $\pi_1(C,t_0)$ acts on $\pi_1(F,s_0)$ by conjugation through lifts to $\pi_1(S,s_0).$ By
Remark~\ref{remark:topological_monodormy_and_cohomological_monodromy_are_same},
the local system associated with this action is identified with the homological invariant $\mathcal{G}_S=\mathcal{R}^1\pi_*\mathbb{Z}_S.$ Under the resulting identification
$$H^2(\pi_1(C,t_0), \pi_1(F,s_0)) \; \cong \; H^2(C, \mathcal{G}_S),$$
the extension class $e(S,\pi)$ equals the Euler class $c(\eta)$ of the fibre bundle $\pi:S\to C$ \cite[Chapter~II, pp.~210, following Lemma~7.19; Chapter~I, Lemma~5.26]{FM94}.

\subsection{Equivalence of algebraic, holomorphic and topological sections} \label{subsection:equivalence_of_algebraic_holomorphic_and_topological_section}

\begin{theorem}\label{theorem:equivalence_of_algebraic_holomorphic_and_topological_sections}
    Let $S$ be a bielliptic surface with its Albanese fibration $\pi:S\to C.$ Let $\pi_B:B\to C$ be the basic elliptic surface associated with $\pi.$ Then the following conditions are equivalent:
    \begin{enumerate}[itemsep=0pt, parsep=0pt, topsep=3pt]
        \item[(i)] $\pi$ admits an algebraic section;
        \item[(ii)] $\pi$ admits a holomorphic section;
        \item[(iii)] $\pi$ admits a topological section; 
        \item[(iv)] the fundamental group extension $e(s,\pi)$ vanishes;
        \item[(v)] the short exact sequence \eqref{equation:fundamental_group_exact_sequence} splits;
        \item[(vi)] the class $\eta$ of $S\to C$ in $\Sha^{\text{an}}(B/C)$ vanishes.
    \end{enumerate}
\end{theorem}
\begin{proof}
    Since $C$ and $S$ are projective, a holomorphic map between their analytic spaces is algebraic by GAGA (\cite[\S~19, Proposition~15]{Ser56}); thus $(i)$ and $(ii)$ are equivalent. Clearly $(ii)$ implies $(iii).$ If $s:C\to S$ is a continuous section of $\pi$, choosing a base point of $S$ on $s(C)$ gives $\pi_* s_*=\text{id}_{\pi_1(C)}$, so $(iii)$ implies $(v).$ Changing base points does not affect the existence of a splitting. The equivalence of $(v)$ and $(iv)$ follows from the definition of the group extension class. Since the extension class $e(S,\pi)$ is identified with the Euler class of the fibre bundle, by Theorem~\ref{theorem:connecting_morphism_is_an_isomorphism}, $\pi:S\to C$, $(iv)$ and $(vi)$ are equivalent. By~\eqref{equation:vanishing_of_euler_class_and_existence_of_topological_section}, $(vi)$ and $(iii)$ are equivalent. Finally, by \eqref{equation:existence_of_holomorphic_section_in_terms_of_Tate-Shafarevich_group}, $(ii)$ and $(vi)$ are equivalent. This completes the proof.
\end{proof}

\begin{proposition}\label{proposition:pi_admits_holomorphic_section_iff_S_is_Jacobian}
    Let $S=(E_1\times E_2)/G$ be a bielliptic surface with its Albanese fibration $\pi\colon S\to C=E_1/G.$ Then $\pi$ admits a holomorphic section if and only if $G$ is cyclic, that is, if and only if $S$ is of type $(a1)$, $(b1)$, $(c1)$, or $(d).$
\end{proposition} 
\begin{proof}
    By Theorem~\ref{theorem:equivalence_of_algebraic_holomorphic_and_topological_sections}, it suffices to work with algebraic sections. Suppose that $\pi$ admits an algebraic section. The argument of Partsch \cite[\S~6, p.~95]{Par13}, based on his Proposition~3.2, applies over $\mathbb{C}$ and gives a product-quotient presentation in which a cyclic group of order $2$, $3$, $4$, or $6$ acts faithfully on the elliptic fibre and fixes its origin. By the Bagnera--de Franchis classification (Table~\ref{table:Bagnera-deFranchis_list}), these presentations give types $(a1)$, $(b1)$, $(c1)$, and $(d)$, respectively. In each of these types the group $G$ is cyclic.

    Conversely, suppose $G$ is cyclic. Then for every $g\in G$, $\sigma(g) \in \text{Aut}(E_2, \mathbf{0}_{E_2}).$ Therefore, the map $x \mapsto (x, \mathbf{0}_{E_2})$ is $G$-equivariant and descends to an algebraic section $s:C\rightarrow S$, $[x]\mapsto[x,y_0].$
\end{proof}

\begin{remark}
    The algebraic section criterion is stated explicitly by Boada De Narvaez
    \cite[Chapter~1, Corollary~3.5, p.~40]{Boa21}.
    Over $\mathbb{C}$, it also follows from Serrano's description of $\text{Num}(S)$ \cite[Theorem~1.4]{Ser90}. In types
    $(a2)$, $(b2)$, and $(c2)$, the numerical class of an Albanese fibre is divisible by $2$, $3$, and $2$, respectively, whereas the image of a section would have intersection number $1$ with the fibre. In the four cyclic cases, a common fixed point of the action of $G$ on $E_2$ gives an algebraic section by the construction in the preceding proof.
\end{remark}

Following the terminology of Partsch
\cite[Section 3, p.~82 and Section 6, p.~95]{Par13}, we shall refer to the four types $(a1)$, $(b1)$, $(c1)$, $(d)$ as \emph{Jacobian} and the remaining three types as \emph{non-Jacobian}, in reference to the Albanese fibration.

\begin{proposition} \label{proposition:order_of_Euler_class}
     Let $S=(E_1\times E_2)/G$ be a bielliptic surface with Albanese fibration $\pi: S\to C=E_1/G.$ With the notation of Proposition~\ref{proposition:basic_elliptic_surface_of_a_bielliptic_surface}, let
     $$\alpha: G\rightarrow \text{Aut}(E_2,\mathbf{0}_{E_2}), \qquad g\mapsto \alpha_g,$$ be the linear part of the action of $G$ on $E_2$, and set $H=\ker(\alpha).$ Then, if $B\to C$ is the basic elliptic surface associated to the Albanese fibration $\pi:S\to C$, and $\eta=\delta(S,B)\in\Sha^{\mathrm{an}}(B/C)$ denotes the class defined by $S$, then the order of the class $\eta$ is $|H|.$ 
\end{proposition}
\begin{proof}
    By Theorem~\ref{theorem:equivalence_of_algebraic_holomorphic_and_topological_sections}, $\eta=0$ if and only if $\pi$ admits a holomorphic section. By Proposition~\ref{proposition:pi_admits_holomorphic_section_iff_S_is_Jacobian}, this occurs precisely in types $(a1)$, $(b1)$, $(c1)$, and $(d).$ In these four types, $H$ is trivial by Table~\ref{table:subgroup_Scheme_of_G_acting_only_by_translatio_on_E2}, so $\eta$ has order $|H|=1.$

    Suppose now that $S$ is of type $(a2)$, $(b2)$, or $(c2).$ Then $\eta\neq 0$. By Table~\ref{table:subgroup_Scheme_of_G_acting_only_by_translatio_on_E2}, the corresponding values of $|G/H|$ are $2$, $3$, and $4$, while the corresponding values of $|H|$ are $2$, $3$, and $2.$ Applying Theorem~\ref{theorem:connecting_morphism_is_an_isomorphism} with $n=|G/H|$ gives
    $$\Sha^{\text{an}}(B/C)\cong 
        \begin{cases}
            (\mathbb Z/2\mathbb Z)^2, & \text{if }S\text{ is of type }(a2),\\
            \mathbb Z/3\mathbb Z,     & \text{if }S\text{ is of type }(b2),\\
            \mathbb Z/2\mathbb Z,     & \text{if }S\text{ is of type }(c2).
        \end{cases}$$
    In each case, every nonzero element of the group has order $|H|.$ Hence the order of the class $\eta$ in $\Sha^{\text{an}}(B/C)$ is $|H|$ in all seven types.
\end{proof}

%% file: fundamental_group_of_bielliptic_surfaces.tex
\section{Fundamental groups of Bielliptic surfaces}\label{section:fundamental_group_of_bielliptic_surfaces}

\subsection{Fundamental groups of Jacobian bielliptic surfaces}\label{subsection:fundamental_group_of_Jacobian_bielliptic_surfaces}
Let $S$ be a Jacobian bielliptic surface, i.e., $S$ of type $(a1)$, $(b1)$, $(c1)$, or $(d).$ Then by Proposition~\ref{proposition:pi_admits_holomorphic_section_iff_S_is_Jacobian}, its Albanese fibration $\pi:S \to C$ admits a holomorphic section, and therefore by Theorem~\ref{theorem:equivalence_of_algebraic_holomorphic_and_topological_sections} the extension~\eqref{equation:fundamental_group_exact_sequence} splits. Hence, 
$$\pi_1(S) \cong \mathbb{Z}^2 \rtimes_{\rho} \mathbb{Z}^2,$$
where $\rho:\mathbb{Z}^2 \to \text{Aut}(\mathbb{Z}^2) \cong GL(2, \mathbb{Z})$ is the monodromy representation of the Albanese fibration, whose matrix representations for different types are given in Table~\ref{table:Bagnera-deFranchis_list}.

\subsection{Fundamental groups of non-Jacobian bielliptic surfaces}\label{subsection:fundamental_groups_of_non-Jacobian_bielliptic_surfaces}

We now compute the fundamental group in the three non-Jacobian types $(a2)$, $(b2)$, and $(c2).$ Let $S$ be a non-Jacobian bielliptic surface and $\pi:S\to C$ be its Albanese fibration. By Proposition~\ref{proposition:pi_admits_holomorphic_section_iff_S_is_Jacobian}, $\pi$ does not admit a holomorphic section, and therefore, by Theorem~\ref{theorem:equivalence_of_algebraic_holomorphic_and_topological_sections}, the extension~\eqref{equation:fundamental_group_exact_sequence} does not split.

The monodromy matrices $A_n$ computed in Section~\ref{subsection:monodormy_computation} give the conjugation action on the fibre lattice $\Lambda_2.$ To compute the presentation for $\pi_1(S)$, we compute the commutator of two lifts of a basis of $\pi_1(C).$ The same construction gives a presentation in the four Jacobian types and identifies the Bieberbach group in each case. Throughout, product of paths are taken in traversal order and $[X,Y]=XYX^{-1}Y^{-1}.$

\begin{theorem} \label{theorem:presentation_for_Non-Jacobian_types}
    Suppose $S=(E_1 \times E_2)/G$ is a bielliptic surface of type $(a2)$, $(b2)$, or $(c2)$, let $s_0\in S$ and put $t_0=\pi(s_0)$, $F=\pi^{-1}(t_0).$ Let $i$ denote the inclusion of the fibre $F$ into the surface $S.$ Then there is a basis $a,b$ of $\pi_1(C,t_0) \cong \mathbb{Z}^2$ and elements $U,V,X,Y\in \pi_1(S,s_0)$ with the following properties: $U$ and $V$ form a basis of $i_*\left(\pi_1(F,s_0)\right) \cong \mathbb{Z}^2$, $\pi_*(X)=a$, $\pi_*(Y)=b$, and $\pi_1(S,s_0)$ is generated by $U,V,X,Y$ with defining relations
    $$[U,V]=[Y,U]=[Y,V]=1,$$
    together with the relations given below. 

    \begin{table}[H]
        \centering
         \begin{tabular}{|c|c|c|c|}
          \hline
          Type & $XUX^{-1}$ & $XVX^{-1}$ & $[X,Y]$\\
          \hline
         $(a2)$ & $U^{-1}$ & $V^{-1}$ & $U^{-1}$ \\
         $(b2)$ & $V$ & $U^{-1}V^{-1}$ & $V$ \\
         $(c2)$ & $V$ & $U^{-1}$ & $U^{-1}$ \\
         \hline
    \end{tabular}
    \end{table}    
\end{theorem}
\begin{proof}
    We will prove the theorem in five steps. Throughout $E_i=\mathbb{C}/\Lambda_i$, $i=1,2.$ Deck transformations are multiplied by composition, and the products of paths are taken in transversal order. 

    \vspace{0.25cm}

    \noindent\textbf{Step 1} (Normalisation of the action of $G$). We use the notations of Section~\ref{section:Bagnera--deFranchis_classification} and of Section~\ref{subsection:monodormy_computation}. As in Section~\ref{section:Bagnera--deFranchis_classification}, we take $g\in G$ such that $\sigma(g)$ generates the image of $\sigma(G)$ in $\text{Aut}(E_2)/E_2 \cong \text{Aut}(E_2, \mathbf{0}_{E_2}).$ With this choice, $\sigma(g)$ is multiplication by $a_g \in \mathbb{C}^*$, i.e., $b_g=\sigma(g)(\mathbf{0}_{E_2})=0.$ Moreover, 
    $$\sigma(G) = T \times \langle \sigma(g) \rangle, \qquad \langle \sigma(g) \rangle \cong \mathbb{Z}/{n\mathbb{Z}}, \quad n\in \{2,3,4,6\},$$
    where $T$ is a group of translations of $E_2.$ Since $\sigma(g)$ is not a translation, $a_g \neq 1.$ 

    An element of $\sigma(G)$ is a translation if and only if its component in $\langle \sigma(g) \rangle$ is trivial. Hence, $\sigma(H)=T$, where $H \subseteq G$ is the subgroup acting on $E_2$ only by translation (see Section~\ref{subsection:monodormy_computation}, the paragraph following the proof of Proposition~\ref{proposition:monodromy_factors_through_G}). As $\sigma$ is injective, it follows that $G=\langle g\rangle \oplus H$, that $g$ has order $n=|G/H|$, and by Table~\ref{table:subgroup_Scheme_of_G_acting_only_by_translatio_on_E2}, that $H$ is cyclic of order $m=2,3,2$ in types $(a2)$, $(b2)$, $(c2)$, respectively. In particular, $m$ divides $n.$ 

    Write $H=\langle h\rangle$, so that $\sigma(h)$ is the translation by $b_h=\sigma(h)(\mathbf{0}_{E_2})$, with $b_h\neq 0$ as $\sigma$ is injective. Since $T$ is contained in the subgroup $E_2^{\sigma(g)}$ of $\sigma(g)$-invariant points (Section~\ref{section:Bagnera--deFranchis_classification}), we have 
    \begin{equation}\label{equation:(a_g-1)b_h=0}
        (a_g-1)b_h=0 \quad \text{in} \quad E_2. 
    \end{equation}
    Let $\delta\in \mathbb{C}$ represent the point $\sigma(h)$, so that $\sigma(h)$ is translation by $\delta+\Lambda_2.$ 
    
    Replacing $g$ by $-g$, and $h$ by $-h$, if necessary, Table~\ref{table:Bagnera-deFranchis_list} and the description of $E_2^{\sigma(g)}$ in Section~\ref{section:Bagnera--deFranchis_classification} give the following choices.
    
    \begin{table}[H]
        \centering
         \begin{tabular}{|c|c|c|c|c|c|}
        \hline
         Type & $m=|H|$ & $n=|G/H|$ & $a_g$ & basis $e_1, e_2$ of $\Lambda_2$ & $\delta$\\
         \hline
         $(a2)$ & $2$ & $2$ & $-1$ & any $e_1,e_2$ with $b_h=e_1/2+\Lambda_2$ & $e_1/2$ \\
         $(b2)$ & $3$ & $3$ & $\omega$ & $1, \omega$ & $\frac{(1-\omega)}{3}$ \\
         $(c2)$ & $2$ & $4$ & $i$ & $1,i$ & $\frac{(1+i)}{2}$ \\
         \hline
    \end{tabular}
    \end{table}  
    In type $(a2)$, the point $b_h$ is a non-zero $2$-torsion point of $E_2$; it is half of a primitive vector of $\Lambda_2$, so we may choose a basis $e_1,e_2$ of $\Lambda_2$ with $b_h=e_1/2+\Lambda_2.$
    
    \vspace{0.25cm}

    \noindent\textbf{Step 2} (Adapting a basis of $\pi_1(C,t_0)$). Put $\Lambda_C = \{z\in \mathbb{C} : z + \Lambda_1 \in G\}$, the inverse image of $G$ under the quotient morphism $\mathbb{C} \to E_1 = \mathbb{C}/\Lambda_1.$ It is a lattice containing $\Lambda_1$ with index $|G|$, and $C = E_1/G \cong \mathbb{C}/\Lambda_C.$ Under the identification $\pi_1(C)\cong\Lambda_C$, the endpoint  homomorphism $\theta:\pi_1(C)\to G$ of Proposition~\ref{proposition:monodromy_factors_through_G} is reduction modulo $\Lambda_1.$ Let $\overline{\theta}:\pi_1(C) \cong \Lambda_C \to G/H$ be the composition $\pi_1(C) \cong \Lambda_C \xrightarrow{\theta} G \to G/H.$ As in Section~\ref{subsection:monodromy_matrices}, we choose a basis $a,b$ of $\Lambda_C$ with $\overline{\theta}(a)=g+H$ and $\overline{\theta}(b)=0.$ Thus, $\theta(b)\in H$ and  $\theta(a)=g+kh$, for some integer $k.$

    We claim that $\theta(b)$ generated $H.$ Since $m$ divides $n$ and $ng=0$, we have $n \theta(a)=0.$ If $y = r\theta(a)+s\theta(b)$ belongs to $H$, reduction modulo $H$ gives $n|r$, so $y=s\theta(b).$ Since $\theta$ is surjective, every element of $H$ has this form, so $\theta(b)$ generates $H$, as claimed.
    
    As $m$ is $2$, or $3$, replacing $b$ by $-b$, if necessary, gives $\theta(b)=h.$ Then, replacing $a$ by $a-kb$ gives $\theta(a)=g.$ Both replacements are unimodular, so $a,b$ is still a basis of $\Lambda_C.$ Thus
    $$\theta(a) = g, \qquad \theta(b)=h.$$

    \vspace{0.25cm}

    \noindent\textbf{Step 3} (The generators and the normal form). The composition $\Phi:\mathbb{C}^2 \to E_1 \times E_2 \to S$ is a universal covering. The second map is a covering because $G$ is finite and it acts freely on $E_1 \times E_2.$ We identify $\pi_1(S,s_0)$ with the group of deck transformations \cite[\S~1.3, Proposition~1.39, pp.~71]{Hat02}. 

    Denote the universal covering $\mathbb{C} \to C = \mathbb{C}/\Lambda_C$ by $q_C.$ Fix $z_0\in q_C^{-1}(t_0)$, and take $\tilde{s}_0 \in \Phi^{-1}(s_0)$ with $\text{pr}_1(\tilde{s}_0)=z_0$, where $\text{pr}_1:\mathbb{C}^2 \to \mathbb{C}$ is the projection onto the first factor.

    Consider the affine maps
    \begin{align*}
        X(z,w) &= (z+a, a_gw), \\
        Y(z,w) &= (z+b, w+\delta), \\
        T_{\lambda}(z,w) &= (z, w+\lambda) \quad(\lambda \in \Lambda_2).
    \end{align*}
    These are deck transformations of $\Phi.$ The maps $X$ and $Y$ lift the actions of $g$ and $h$, respectively, and $U=T_{e_1}$ and $V=T_{e_2}$ are the two fibre translations. Since $T_{\lambda}T_{\mu}=T_{\lambda+\mu}$, we have $U^rV^s=T_{re_1+se_2}$, for $r,s\in \mathbb{Z}.$

    Let $D:\mathbb{C}^2 \to S$ be a deck transformation of $\Phi.$ Since the following diagram is commutative
    \begin{equation}\label{commutative_diagram}
        \begin{tikzcd}
            \mathbb{C}^2 \arrow[r,"\Phi"] \arrow[d, "\text{pr}_1"] & S \arrow[d,"\pi"] \\
            \mathbb{C}^2 \arrow[r,"q_C"] & E_1,
        \end{tikzcd}
    \end{equation}
    we have $q_C(\text{pr}_1(D(z,w)))= q_c(z)$, i.e., $\text{pr}_1(D(z,w))-z \in \Lambda_C$ for all $(z,w)\in \mathbb{C}^2.$ This is a continuous function on the connected space $\mathbb{C}^2$ with values in the discrete subgroup $\Lambda_C$, hence a constant $t_D \in \Lambda_C.$ Thus, \begin{equation}\label{equation:deck_transformation_of_Phi_lies_over_the_deck_transformation_of_q_C}
        \text{pr}_1 \circ D = \tau_{t_D} \circ \text{pr}_1, \qquad \tau_t(z)=z+t,
    \end{equation}
    that is, $D$ lies over the deck transformation $\tau_{t_D}$ of $q_C.$ Clearly, $t_{D\circ D'} = t_D + t_{D'}$, and $t_X=a$, $t_Y=b$, $t_{T_{\lambda}}=0.$

    Let $[\gamma]\in \pi_1(S,s_0)$ and $\widetilde{\gamma}$ be the lift of $\gamma$ through the universal covering $\Phi:\mathbb{C}^2 \to S$ starting at $\tilde{s}_0.$ If $D$ corresponds to $[\gamma]$, then by the commutative diagram \eqref{commutative_diagram} and \eqref{equation:deck_transformation_of_Phi_lies_over_the_deck_transformation_of_q_C} the path $\text{pr}_1 \circ \widetilde{\gamma}$ is the lift of $\pi \circ \gamma$ starting at $z_0.$ It ends at $\text{pr}_1(D(z_0))=z_0+t_{D}.$ Hence, under the above identifications, 
    \begin{equation}\label{equation:image_of_pi_*}
        \pi_*(D)=t_D, \qquad \text{in particular} \quad \pi_*(X)=a, \quad \pi_*(Y)=b.
    \end{equation}
    We claim that every deck transformation $D$ can be written uniquely as
    \begin{equation}\label{equation:normal_form}
        D=T_{\lambda}Y^qX^p=U^rV^sY^qX^p, \qquad \lambda = re_1+se_2\in \Lambda_2, \quad p,q,r,s \in \mathbb{Z}.
    \end{equation}
    To prove the claim, write $t_D=pa+qb$, $p,q\in \mathbb{Z}.$ Then $D'=D\circ (Y^qX^p)^{-1}$ satisfies $t_{D'}=0$, i.e., $\text{pr}_1\circ D' = \text{pr}_1.$ Let $(z,w)\in \mathbb{C}^2$ and write $D'(z,w) = (z,w').$ Since $\Phi(z,w')=\Phi(z,w)$, there is $x\in G$ with 
    $$(z+\Lambda_1, w'+\Lambda_2) = x\cdot (z+\Lambda_1, w+\Lambda_2) =(z+x+\Lambda_1, \sigma(x)(w+\Lambda_2)).$$
    As $G$ acts on $E_1$ by translation, comparing the first coordinates gives $x=0$, hence, $w'-w\in \Lambda_2.$ Again, by continuity, $w'-w$ is a constant $\lambda \in \Lambda_2$, so $D'=T_{\lambda}$ and $D=T_{\lambda}Y^1X^p.$ For uniqueness, suppose $D=T_{\lambda}Y^1X^p = D=T_{\lambda'}Y^1X^p.$ Comparing $t$ gives $pa+qb=p'a+q'b$, so $(p,q)=(p',q').$ Canceling $Y^qX^p$ then gives $\lambda=\lambda'.$ This proves the claim. In particular, $U,V,X,Y$ generate $\pi_1(S,s_0).$

    By exactness of \eqref{equation:fundamental_group_exact_sequence}, and \eqref{equation:image_of_pi_*}, \eqref{equation:normal_form}, we have 
    $$i_*(\pi_1(F,s_0)) = \text{ker}(\pi_*) = \{D:t_D=0\}=\{T_{\lambda}:\lambda\in \Lambda_2\}.$$
    Therefore, $\lambda \mapsto T_{\lambda}$ gives an isomorphism $\Lambda_2 \xrightarrow{\sim} i_*(\pi_1(F,s_0))$ sending the basis $e_1,e_2$ to $U,V.$ Hence, $U,V$ form a basis of $i_*(\pi_1(F,s_0)).$
    
    \vspace{0.25cm}

    \noindent\textbf{Step 4} (The relations). The affine maps $U,V,Y$ are translation of $\mathbb{C}^2$, and hence commute. Direct computation gives 
    $$XT_{\lambda}X^{-1}= T_{a_g \lambda}, \qquad [X,Y] = T_c, \quad c = (a_g-1)\delta \in \Lambda_2.$$
    The table below gives the calculations in the chosen fiber basis. 
    \begin{table}[H]
        \centering
         \begin{tabular}{|c|c|c|c|}
         \hline
         Type & $a_ge_1$ & $a_ge_2$ & $c$\\
         \hline
         $(a2)$ & $-e_1$ & $-e_2$ & $-e_1$\\
         $(b2)$ & $e_2$ & $-e_1-e_2$ & $(\omega -1)(1-\omega)/3=\omega=e_2$ \\
         $(c2)$ & $e_2$ & $-e_1$ & $(i-1)(1+i)/2 =-1=-e_1$\\
         \hline
    \end{tabular}
    \end{table}  
    In the middle row, $(1-\omega)^2=-3\omega.$ Together with the action of $A_n$ on the basis elements $e_1, e_2$, these formulas give the stated relations.

    \vspace{0.25cm}

    \noindent\textbf{Step 5} (The relations give a presentation). Let $P$ be the abstract group defined by the generators $U,V,X,Y$ and the relations of Theorem~\ref{theorem:presentation_for_Non-Jacobian_types}. By Step 4, there is a homomorphism $\varphi:P\to \pi_1(S,s_0)$ sending each generator to the element of the same name. By Step 3, $\varphi$ is surjective. We show that its kernel is trivial. 

    In $P$, the generators $U,V,Y$ commute, so for $W(\mathbf{z})=U^r V^s Y^q$, $\mathbf{z} = 
    \begin{pmatrix}
        r \\
        s \\
        q
    \end{pmatrix}$, $r,s,q \in \mathbb{Z}$, defines a homomorphism $W:\mathbb{Z}^3 \to P.$ The relation $[X,Y]=U^{c_1}V^{c_2}$ gives $XYX^{-1}=U^{c_1}V^{c_2}Y.$ The exponent vectors of $XUX^{-1}$ and $XVX^{-1}$ are the first two columns of $A_n$. Consequently, 
    $$XW(\mathbf{z})X^{-1} = (XUX^{-1})^r(XVX^{-1})^s(XYX^{-1})^t = W(M_{n,c}\mathbf{z}), \qquad 
    M_{n,c}=\begin{pmatrix} 
            A_n & [c]\\
            0 & 1
        \end{pmatrix}.$$
    In particular, $XW(\mathbf{z})=W(M_{n,c}\mathbf{z})X.$ Since $\text{det}(A_n)=1$, we have $\text{de}(M_{n,c})=\text{det}(A_n)=1.$ Thus, $M_{n,c}$ is invertible over $\mathbb{Z}.$ Substituting $M_{n,c}^{-1}\mathbf{z}$ for $\mathbf{z}$ in the conjugation identity gives $XW(M_{n,c}^{-1}\mathbf{z})X^{-1}=W(\mathbf{z})$,and hence $X^{-1}W(\mathbf{z})=W(M_{n,c}^{-1}\mathbf{z})X^{-1}.$ By repeated applications, these identities give $X^pW(\mathbf{z})=W(M_{n,c}^p\mathbf{z})X^p$ for every $p\in\mathbb{Z}.$ Further, it follows that the product of two expressions of the form $W(\mathbf{z})X^p$ has the same form:
    $$\bigl(W(\mathbf{z})X^p\bigr)\bigl(W(\mathbf{z}')X^{p'}\bigr) = W(\mathbf{z}+M_{n,c}^p\mathbf{z}')X^{p+p'}.$$
    Since every generator and its inverse has this form, every element of $P$ can be written as $U^rV^sY^qX^p$, $r,s,p,q\in \mathbb{Z}.$

    Now suppose that $\varphi(U^rV^sY^qX^p)=1$, i.e., $T_{re_1+se_2}Y^qX^p=\text{id}.$ By uniqueness in \eqref{equation:normal_form}, $p=q=0$ and $re_1+se_2=0$, so $r=s=0.$ Hence, $\varphi$ is injective, and $\pi_1(S,s_0)\cong P.$ This completes the.
\end{proof}

In types $(a1)$, $(b1)$, $(c1)$, and $(d)$, the subgroup $H$ is trivial. Choose $a,b$ such that $\theta(a)=g$ and $\theta(b)=0.$ The preceding proof applies with $\delta=0.$ Thus, the common relations are
$$[U,V]=[Y,U]=[Y,V]=[X,Y]=1,$$
and the remaining relations are
$$\begin{array}{|c|c|c|}
        \hline
        \text{Type} & XUX^{-1} & XVX^{-1} \\ 
        \hline
        (a1) & U^{-1} & V^{-1} \\
        (b1) & V & U^{-1}V^{-1} \\
        (c1) & V & U^{-1} \\
         (d)  & V^{-1} & UV \\
         \hline
\end{array}$$
The last row follows from multiplication by $-\omega$ in the basis $1,\omega.$ The commuting lifts $X,Y$ give the splitting of the extension \eqref{equation:fundamental_group_exact_sequence} and recover $\pi_1(S)\cong\mathbb Z^2\rtimes_\rho\mathbb Z^2.$

\begin{corollary}\label{corollary:uniform_semi-direct_oroduct}
    Let $S$ be a bielliptic surface of any of the seven types, and let $U,V,X,Y\in \pi_1(S)$ be as in Theorem~\ref{theorem:presentation_for_Non-Jacobian_types} and the subsequent discussion of the Jacobian types. Then $K=\langle U,V,Y \rangle \cong \mathbb{Z}^3$ is a normal subgroup of $\pi_1(S)$, and 
    $$\pi_1(S) \cong \mathbb{Z}^3 \rtimes_{M_{n,c}} \mathbb{Z}, \qquad M_{n,c}=
    \begin{pmatrix}
        A_n & [c] \\
        0 & 1
    \end{pmatrix},$$
    where $1\in \mathbb{Z}$ acts on $K$ by conjugation by $X$, written in the ordered basis $U,V,Y$ of $K$, and $[c]=
    \begin{pmatrix}
        c_1\\
        c_2
    \end{pmatrix}$ is defined by the relation $[X,Y]=U^{c_1}V^{c_2}.$ Thus $[c]=\mathbf{0}$ in the Jacobian types, and $[c]$ is 
    $\begin{pmatrix}
        -1\\
        0
    \end{pmatrix}$,  
    $\begin{pmatrix}
        0\\
        1
    \end{pmatrix}$ and 
    $\begin{pmatrix}
        -1\\
        0
    \end{pmatrix}$ in types $(a2)$, $(b2)$ and $(c2)$, respectively.
\end{corollary}
\begin{proof}
    The basis $a,b$ of $\pi_1(C)$ gives a homomorphism $\Psi: \pi_1(S) \xrightarrow{\pi_*} \pi_1(C) \to \mathbb{Z}$, where the later map is given by $pa+qb \mapsto p.$ Since $U,V$ lie in $\text{ker}(\pi_*)$, and $\pi_*(X)=a$, $\pi_*(Y)=b$, we have 
    $$\Psi(U)=\Psi(V)=\Psi(Y)=0, \quad \Psi(X)=1.$$
    In particular, $\Psi$ is surjective. 

    Clearly $K \subseteq \text{ker}(\Psi).$ On the other hand, by the proof of Theorem~\ref{theorem:presentation_for_Non-Jacobian_types}, every element $\gamma \in \pi_1(S)$ can be written uniquely as $\gamma = U^rV^sY^qX^p$ with $p,q,r,s\in \mathbb{Z}.$ Then $\Psi(\gamma)=p$, so $\gamma \in \text{ker}(\Psi)$ forces $p=0$ and $\gamma=U^rV^sY^q.$ Hence, $K=\text{ker}(\Psi).$ In particular, $K$ is normal.

    The homomorphism $\mathbb{Z} \to \pi_1(S)$ given by $p \mapsto X^p$ is a right inverse of $\Psi.$ Therefore, the short exact sequence $\mathbf{1} \to K \to \pi_1(S) \xrightarrow{\Psi} \mathbb{Z} \to \mathbf{1}$ splits, and we have $\pi_1(S) \cong K \rtimes \mathbb{Z}$, where $1\in \mathbb{Z}$ acts by $k \mapsto XkX^{-1}.$ By the relations of Theorem~\ref{theorem:presentation_for_Non-Jacobian_types}, $XUX^{-1}$ and $XVX^{-1}$ are the words in $U,V$ whose exponent vectors are the two columns of $A_n.$ Moreover, $XYX^{-1}=[X,Y]\,Y=U^{c_1}V^{c_2}Y.$ Hence, the matrix of conjugation by $X$ on $K$, in the basis $U,V,Y$, is $M_{n,c}.$

    In the Jacobian types, we have $[X,Y]=1$, so $[c]=\mathbf{0}.$ In the non-Jacobian types, the table in Theorem~\ref{theorem:presentation_for_Non-Jacobian_types} gives $[X,Y]=U^{-1}$, $V$ and $U^{-1}$ in types $(a2)$, $(b2)$ and $(c2)$, respectively, which gives the stated values of $[c].$
\end{proof}

\begin{remark}
    Umemura gave presentations of $\pi_1(S)$ for all seven types \cite[\S~2.1, Lemmas~2.1.5--2.1.11]{Ume75}, using Suwa's normal form $S=A/\langle g_5\rangle$ \cite[p.~473]{Suw69}. Here $A=\mathbb{C}^2/\Lambda$ is an abelian surface and $g_5$ is the affine automorphism $(u,\zeta) \mapsto (u+\tfrac1n,\alpha\zeta)$ of $\mathbb{C}^2$, with $n\in \{2,3,4,6\}$ and $\alpha$ a primitive $n$-th root of unity. His generators are the periods $g_1,g_2, g_3,g_4$ of $A$ together with $g_5$, and his presentation describes the extension $\mathbf{0} \to \Lambda \to \pi_1(S) \to \mathbb{Z}/n\mathbb{Z}\to \mathbf{1}$ \cite[(2.1.4)]{Ume75}.

    Umemura's types I\,i), I\,ii), II\,i), II\,ii), III\,i), III\,ii) and IV are, respectively, our types $(a1)$, $(a2)$, $(b1)$, $(b2)$, $(c1)$, $(c2)$ and $(d).$ Under this correspondence, the assignment
    $$g_1 \mapsto X^{n},
    \qquad g_2 \mapsto U,
    \qquad g_3 \mapsto Y,
    \qquad g_4 \mapsto V,
    \qquad g_5 \mapsto X$$
    carries Umemura's relations to ours, so the two presentations agree up to the redundant generator $g_1.$ For instance, in type $(b2)$, relations $(b)$, $(c)$, $(d)$ of \cite[Lemma~2.1.8]{Ume75} read
    $$X^{-1}UX = U^{-1}V^{-1},\qquad X^{-1}YX = U^{-1}Y,\qquad X^{-1}VX = U,$$
    which are equivalent to $XUX^{-1}=V$, $XVX^{-1}=U^{-1}V^{-1}$ and $[X,Y]=V$ in Theorem~\ref{theorem:presentation_for_Non-Jacobian_types}. The relation $(e)$ $g_5^{\,3}=g_1$ only eliminates the redundant generator $g_1$. The other six types are checked in the same way.

    Nevertheless, the two presentations describe different extensions and serve different purposes. Umemura's normal subgroup $\Lambda$ is the full translation subgroup $L=\langle U,V,Y,X^{n}\rangle$ of $\pi_1(S)$, and his exact sequence
    $\mathbf{0}\to \Lambda \to \pi_1(S) \to \mathbb{Z}/{n\mathbb{Z}} \to \mathbf{1}$
    corresponds to the abelian cover $A\to S.$ Our generators are adapted instead to the Albanese fibration $\pi\colon S\to C$: $U,V$ span $i_*\pi_1(F) \cong \mathbb{Z}^2$, and $X,Y$ lift a basis $a,b$ of $\pi_1(C)\cong \mathbb{Z}^2.$ So our presentation is a presentation of the extension \eqref{equation:fundamental_group_exact_sequence}. Conjugation by $X$ gives the monodromy $A_n$, and the extension class is recorded by the single commutator $[X,Y]$, which is trivial exactly in the Jacobian types. Umemura does not consider the Albanese extension. Finally, our presentation gives the uniform semi-direct product description $\pi_(S) \cong \mathbb{Z}^3 \rtimes_{M_{n,c}} \mathbb{Z}.$
\end{remark}

\subsection{Bieberbach groups}

An $n$-dimensional \textit{\textbf{crystallographic group}} is a discrete subgroup $\Gamma$ of isometries of the Euclidean $n$-space $\mathbb{R}^n$ such that the orbit space $\mathbb{R}^n/\Gamma$ is compact. A torsion-free crystallographic group is called a \textit{\textbf{Bieberbach group}}. Its quotient
$\mathbb{R}^n/\Gamma$ is a closed flat manifold with fundamental group $\Gamma.$ We call $\Gamma$ orientable if all its elements
preserve orientation \cite[\S~1--2]{LRT25}.

The map taking an isometry to its linear part is a homomorphism. Its kernel $L$ in $\Gamma$ is the group of translations of $\Gamma.$ By the first Bieberbach theorem, $L$ is a lattice of rank $n$ and has finite index in $\Gamma.$ If $\Gamma$ is torsion-free, then $\Gamma/L$ is called the \textit{holonomy group} of $\Gamma.$ It is usually denoted by $\text{Hol}(\Gamma)$ and can be viewed either as the group of linear parts of elements of $\Gamma$ or as a group acting on $L$ by conjugation. Indeed, if $T_v$ is translation by $v$ and $\gamma(x)=Ax+t$, then $\gamma T_v\gamma^{-1}=T_{Av}$.

\begin{proposition}\label{proposition:identification_with_Bieberbach_groups}
    For every complex bielliptic surface $S$, the fundamental group $\pi_1(S)$ is an orientable four-dimensional Bieberbach group. Its holonomy is naturally isomorphic to $G/H.$
\end{proposition}
\begin{proof}
    Let $\Gamma$ be the group of deck transformations of the universal covering $\mathbb{C}^2\to S$, so that $\Gamma \cong \pi_1(S).$ In the notation of the preceding presentations, every element is of the form $T_\lambda Y^qX^p$, with $\lambda\in\Lambda_2$ and $p,q\in\mathbb{Z}$. Its linear part is $(z,w)\mapsto (z,a_g^p w).$
    
    Since $a_g$ is a root of unity, multiplication by $a_g^p$ is a rotation of the second complex coordinate, and therefore it is an orientation-preserving orthogonal transformation of $\mathbb{C}^2 \cong \mathbb{R}^4.$ Thus $\Gamma$ acts by orientation-preserving isometries of the Euclidean space $\mathbb{R}^4.$

    Let $L_0$ be the subgroup of translations by $\Lambda_1\oplus\Lambda_2.$ This is the group of deck transformations of the regular covering $\mathbb C^2\to E_1\times E_2.$ The covering $E_1\times E_2\to S$ induces a surjective homomorphism $\Gamma\to G$ with kernel $L_0.$ Thus $\Gamma$ has $|G|$ cosets of $L_0.$ Each coset is closed and discrete in the Euclidean isometry group, so $\Gamma$ is discrete. Further, the quotient $\mathbb{C}^2/\Gamma$ is compact because it is a continuous image of the torus $\mathbb C^2/L_0$. 
    
    The first-coordinate displacement of $T_\lambda Y^qX^p$ is $pa+qb.$ For a finite-order element this displacement must vanish, since it adds under composition. As $a,b$ form a lattice basis, we obtain $p=q=0.$ The element is then a fibre translation $T_\lambda$, which has finite order only when $\lambda=0.$ Hence $\Gamma$ is torsion-free, and $\pi_1(S)\cong\Gamma$ is an orientable four-dimensional Bieberbach group. 

    Let $L$ denote the full translation subgroup of $\Gamma$ and put $n=|G/H|.$ Since $a_g$ has order $n$, the linear part of $T_\lambda Y^qX^p$ is a translation exactly when $n$ divides $p.$ Consequently,
    $$L=\langle U,V,Y,X^n\rangle\cong\mathbb Z^4.$$

    These four translations commute, and the uniqueness of the normal form shows that they form a basis of $L.$

    The linear-part homomorphism on $\Gamma$ factors through $\Gamma\to G$. The induced map on $G$ sends $g'\in G$ to $(z,w)\mapsto(z,a_{g'}w)$ and has kernel $H.$ It therefore identifies the holonomy group $\Gamma/L$ with $G/H.$

    Under this identification, the class of $X$ corresponds to $g+H.$ Conjugation by $X$ acts on $\langle U,V,Y\rangle$ by $M_{n,c}$ and fixes $X^n.$ Thus the holonomy generator acts on $L$ by $\text{diag}(M_{n,c},1)$ in the ordered basis $U,V,Y,X^n.$
\end{proof}

\subsection{First homology}\label{section:first_homology}

Throughout this subsection, we keep the notation of Theorem~\ref{theorem:presentation_for_Non-Jacobian_types}, of its Jacobian analogue, and of Corollary~\ref{corollary:uniform_semi-direct_oroduct}. Thus, $\pi_1(S)$ is generated by $U,V,X,Y$, the fibre lattice 
$$\Lambda := \Lambda_2 = \mathbb{Z} e_1 \oplus \mathbb{Z} e_2$$
is identified with $\langle U,V\rangle \cong \mathbb{Z}^2$ via $U\leftrightarrow e_1$, $V\leftrightarrow e_2.$ The matrix $A_n\in \text{SL}(2,\mathbb{Z})$ is the matrix of conjugation by $X$ on $\Lambda$ (Table~\ref{table:monodromy_matrices}), and $c=c_1e_1+c_2e_2 \in \Lambda$ is defined by $[X,Y]=U^{c_1}V^{c_2}.$ By Corollary \ref{corollary:uniform_semi-direct_oroduct},

\begin{equation}\label{equation:values_of_c}
c=0 \ \text{in types $(a1)$, $(b1)$, $(c1)$, $(d)$}, \qquad c=-e_1,\ e_2,\ -e_1 \ \text{in types $(a2)$, $(b2)$, $(c2)$, respectively.}
\end{equation}
We write 
$$N_0:=(A_n-I)\Lambda \subseteq \Lambda,\qquad N:=N_0+\mathbb{Z} c \subseteq \Lambda.$$ 

\begin{lemma}\label{lemma:abelianization_of_fundamental_group}
    Let $S$ be a complex bielliptic surface. Then there is an isomorphism $$H_1(S,\mathbb{Z}) \cong \pi_1(S)^{\text{ab}} \cong \mathbb{Z}\bar{X} \oplus \mathbb{Z}\bar{Y} \oplus \Lambda/N,$$
    where $\bar{X},\bar{Y}$ denote the images of $X,Y.$
\end{lemma}
\begin{proof}
    Since $S$ is path connected, the Hurewicz map induces an isomorphism $\pi_1(S)^{\text{ab}}\cong H_1(S,\mathbb{Z})$ \cite[Theorem~2A.1, p.~166]{Hat02}. If a group is given by generators and relations, its abelianization is the abelian group with the same generators and the same relations, read additively; this follows directly from the universal property of abelianization.

    We read the relations of Theorem~\ref{theorem:presentation_for_Non-Jacobian_types} (respectively of its Jacobian analogue in Section~\ref{subsection:fundamental_groups_of_non-Jacobian_bielliptic_surfaces}) additively. The relations $[U,V]=[Y,U]=[Y,V]=1$ become trivial. Write $A_n=(a_{ij}).$ Since the columns of $A_n$ record the exponents of $U,V$ in $XUX^{-1}$ and $XVX^{-1}$, the relations $XUX^{-1}=U^{a_{11}}V^{a_{21}}$ and $XVX^{-1}=U^{a_{12}}V^{a_{22}}$ become 
    $$\bar{U} = a_{11}\bar{U} + a_{21}\bar{V}, \qquad \bar{V} = a_{12}\bar{U} + a_{22}\bar{V},$$
    that is, $(A_n-I)e_1 = (A_n-I)e_2 = 0$ under $\bar{U} \leftrightarrow e_1$, $\bar{V} \leftrightarrow e_2.$ Finally, $[X,Y] = U^{c_1}V^{c_2}$ becomes $0 = c_1\bar{U} + c_2 \bar{V}$, i.e.\ $c=0.$ In the Jacobian types this relation is $[X,Y]=1$, which agrees with \eqref{equation:values_of_c}. No relation involves $\bar{X}$ or $\bar{Y}$ after abelianization. Hence
    $$\pi_1(S)^{\text{ab}} 
    \cong 
    \mathbb{Z}\bar{X}
    \oplus \mathbb{Z}\bar{Y}
    \oplus
    \big(\mathbb{Z}\bar{U}
    \oplus \mathbb{Z}\bar{V}\big)\big/\big\langle (A_n-I)e_1,\,(A_n-I)e_2,\,c\big\rangle \cong
    \mathbb{Z}\bar{X}\oplus \mathbb{Z}\bar{Y} \oplus \Lambda/N.$$
\end{proof}

\begin{proposition}\label{proposition:first_homology}
  Let $S$ be a complex bielliptic surface. Then
  $$H_1(S,\mathbb{Z}) \cong \mathbb{Z}^2 \oplus T(S),$$
  where the finite group $T(S)=\Lambda/N$ is given in Table~\ref{table:torsion_subgroup_of_first_homology}.
 \begin{table}[H]
    \centering
    \renewcommand{\arraystretch}{1.25}
    \begin{tabular}{|c|c|c|}
        \hline
        Type & $\Lambda/N_0$ & $T(S)=\Lambda/N$ \\
        \hline
            $(a1)$ & $(\mathbb{Z}/{2\mathbb{Z}})^2$ & $(\mathbb{Z}/{2\mathbb{Z}})^2$ \\
      
            $(a2)$  & $(\mathbb{Z}/{2\mathbb{Z}})^2$ & $\mathbb{Z}/{2\mathbb{Z}}$ \\
       
            $(b1)$  & $\mathbb{Z}/{3\mathbb{Z}}$ & $\mathbb{Z}/{3\mathbb{Z}}$ \\
        
            $(b2)$  & $\mathbb{Z}/{3\mathbb{Z}}$ & $\mathbf{0}$ \\
       
            $(c1)$  & $\mathbb{Z}/{2\mathbb{Z}}$ & $\mathbb{Z}/{2\mathbb{Z}}$ \\
        
            $(c2)$  & $\mathbb{Z}/{2\mathbb{Z}}$ & $\mathbf{0}$ \\
       
            $(d)$ & $\mathbf{0}$ &$\mathbf{0}$ \\
        \hline
    \end{tabular}
    \caption{The torsion subgroup $T(S)$ of $H_1(S, \mathbb{Z})$}
    \label{table:torsion_subgroup_of_first_homology}
\end{table}
\end{proposition}
\begin{proof}
    For $v\in \Lambda$ we write $\bar{v}$ for its class in $\Lambda/N_0$; since $N_0 \subseteq N$, we use the same notation for its image in $\Lambda/N = (\Lambda/N_0)/\langle \bar{c}\rangle.$ By Lemma~\ref{lemma:abelianization_of_fundamental_group}, it suffices to compute $\Lambda/N_0$ and the image of $c$ in it. We use the matrices $A_n$ of Table~\ref{table:monodromy_matrices} and the vectors $c$ of \eqref{equation:values_of_c}.

    \smallskip\noindent\emph{Types $(a1)$, $(a2)$; $n=2$.} Here $A_2=-I$, so $N_0=2\Lambda$ and $\Lambda/N_0=(\mathbb{Z}/{2\mathbb{Z}})^2$ with basis $\bar{e}_1,\bar{e}_2$. In type $(a1)$ we have $c=0$, so $T(S)=(\mathbb{Z}/{2\mathbb{Z}})^2.$ In type $(a2)$ we have $c=-e_1$, so $T(S)=(\mathbb{Z}/{2\mathbb{Z}})^2/\langle\bar{e}_1\rangle \cong \mathbb{Z}/{2\mathbb{Z}}$, generated by $\bar{e}_2$.

    \smallskip\noindent\emph{Types $(b1)$, $(b2)$; $n=3$.} Here $A_3 e_1 = e_2$ and $A_3 e_2 = -e_1 - e_2$, so
    $$N_0 = \langle -e_1+e_2,\ -e_1-2e_2\rangle.$$ 
    Thus $\bar{e}_1 = \bar{e}_2$ in $\Lambda/N_0$. Subtracting the two generators shows that $3e_2\in N_0$. Hence $\Lambda/N_0$ is cyclic, generated by $\bar{e}_2$, of order dividing $3$. The homomorphism $\varphi:\Lambda \to \mathbb{Z}/{3\mathbb{Z}}$ given by $e_1,e_2 \mapsto 1$ is surjective. It kills both generators of $N_0$, because $\varphi(-e_1+e_2)=0$ and $\varphi(-e_1-2e_2)=-3=0.$ Therefore $\Lambda/N_0 \cong \mathbb{Z}/{3\mathbb{Z}}$ via $\varphi$. In type $(b1)$ we have $c=0$, so $T(S)=\mathbb{Z}/{3\mathbb{Z}}.$ In type $(b2)$ we have $c=e_2$, and $\varphi(c)=1$ generates $\mathbb{Z}/{3\mathbb{Z}}$, so $T(S)=\mathbf{0}.$

    \smallskip\noindent\emph{Types $(c1)$, $(c2)$; $n=4$.} Here $A_4e_1=e_2$ and $A_4e_2=-e_1$, so
    $$N_0 = \langle -e_1+e_2,\ -e_1-e_2\rangle.$$
    Thus $\bar{e}_1 = \bar{e}_2$, and $2e_2\in N_0$. The homomorphism $\varphi:\Lambda\to \mathbb{Z}/{2\mathbb{Z}}$ given by $e_1,e_2\mapsto1$ is surjective and kills $N_0$. Hence $\Lambda/N_0 \cong \mathbb{Z}/{2\mathbb{Z}}$, generated by $\bar{e}_1$. In type $(c1)$ we have $c=0$, so $T(S)=\mathbb{Z}/{2\mathbb{Z}}.$ In type $(c2)$ we have $c=-e_1$ and $\varphi(c)=1$, so $T(S)=\mathbf{0}.$

    \smallskip\noindent\emph{Type $(d)$; $n=6$.} Here $A_6e_1=-e_2$ and $A_6e_2=e_1+e_2$, so $N_0 = \langle -e_1-e_2,\ e_1\rangle = \Lambda$. Hence $\Lambda/N_0=0$ and $T(S)=\mathbf{0}.$

    \smallskip In every case $\Lambda/N$ is finite. By Lemma~\ref{lemma:abelianization_of_fundamental_group}, $H_1(S,\mathbb{Z}) \cong \mathbb{Z}^2 \oplus T(S)$ with $T(S)$ as in Table~\ref{table:torsion_subgroup_of_first_homology}. In particular, $\text{rank}H_1(S,\mathbb{Z}) = 2 = b_1(S)$, as it must be (Definition~2.1).
\end{proof}

\begin{remark}
    The group $H_1(S,\mathbb{Z})$ of a complex bielliptic surface was first computed by Iitaka \cite{Iit69}, in his study of deformations of compact complex surfaces. Table~\ref{table:torsion_subgroup_of_first_homology} agrees with his computation (In his numbering the types $1, 2, \dots, 7$ corresponds to our $(a1), (a2), \ldots, (d)$). The integral homology was later recomputed by Serrano, using the structure of $S$ as a quasi-bundle over $E_2/\sigma(G)\cong\mathbb P^1$; see \cite{Ser90}. Our argument differs from both. We compute $H_1(S,\mathbb{Z})$ directly from the presentation of $\pi_1(S)$ adapted to the Albanese fibration (Theorem~\ref{theorem:presentation_for_Non-Jacobian_types}). 
\end{remark}